\documentclass[10.5pt,a4paper,aps,prb,preprintnumbers,amsmath,amssymb,twocolumn,longbibliography,superscriptaddress]{revtex4-2}

\usepackage{amsmath}
\usepackage{amssymb}
\usepackage{mathtools}
\usepackage[utf8]{inputenc}
\usepackage[T1]{fontenc}
\usepackage{graphicx}
\usepackage{bbold}
\usepackage{braket}
\usepackage{physics}
\usepackage{here}
\usepackage{wrapfig}
\usepackage{color}
\usepackage{array}
\usepackage{comment}
\usepackage{tikz}

\usepackage{amsfonts}
\usepackage{algorithm}
\usepackage{algpseudocode}
\usepackage{geometry}
\usepackage{enumitem}
\usepackage{newtxtext, newtxmath} 

\newcommand{\pheader}[1]{{\emph{#1}}\textemdash}

\begin{document}

\title{A Fermionic Gaussian Solver for Quadratic Constrained Optimisation Problems}

\author{Utso Bhattacharya}
\affiliation{Institute for Theoretical Physics, ETH Zürich, Zürich, Switzerland}
\affiliation{IBM Research Europe – Zurich, Säumerstrasse 4, 8803 Rüschlikon, Switzerland}
\author{Filip Marijanovic}
\affiliation{Institute for Theoretical Physics, ETH Zürich, Zürich, Switzerland}
\author{Yi-Fan Qu}
\affiliation{Institute for Theoretical Physics, ETH Zürich, Zürich, Switzerland}
\author{Lorenzo Fioroni}
\affiliation{Laboratory of Theoretical Physics of Nanosystems, École Polytechnique Fédérale de Lausanne (EPFL), CH-1015 Lausanne, Switzerland}
\affiliation{Center for Quantum Science and Engineering, École Polytechnique Fédérale de Lausanne (EPFL), CH-1015 Lausanne, Switzerland}
\author{Vincenzo Savona}
\affiliation{Laboratory of Theoretical Physics of Nanosystems, École Polytechnique Fédérale de Lausanne (EPFL), CH-1015 Lausanne, Switzerland}
\affiliation{Center for Quantum Science and Engineering, École Polytechnique Fédérale de Lausanne (EPFL), CH-1015 Lausanne, Switzerland}
\author{Manfred Sigrist}
\affiliation{Institute for Theoretical Physics, ETH Zürich, Zürich, Switzerland}
\author{Eugene Demler}
\affiliation{Institute for Theoretical Physics, ETH Zürich, Zürich, Switzerland}
\begin{abstract}
{Quadratic constrained binary optimization (QCBO) is central to combinatorial decision-making, yet binary variables and feasibility constraints make such problems computationally hard. We introduce Constrained Fermionic Gaussian Annealing (C-FGA), which maps binary variables to fermionic occupations and linear inequalities to continuous slack variables. A hybrid projected imaginary-time flow jointly optimizes both within a fermionic Gaussian ansatz with the number of parameters scaling quadratically in system size. Benchmarked against Gurobi, C-FGA achieves favorable quality–runtime trade-offs.
}

\end{abstract}

\maketitle

Optimization problems lie at the heart of decision-making across science, engineering, and finance~\cite{Mehta2015, Koch2025}. \textit{Quantum-inspired algorithms} have emerged as a powerful framework for large-scale optimization on classical hardware, exploiting dynamical principles from quantum many-body physics to guide systems toward low-energy configurations. This perspective has motivated a diverse set of approaches: imaginary-time Schr\"odinger dynamics for global energy minimization~\cite{Amara1993}, tensor-network methods for compactly representing large optimization landscapes~\cite{Mugel2022, Luchnikov2024, Zhao2025}, and neural-network-based heuristics that couple quantum annealing concepts with conventional learning architectures~\cite{Hidayat2025}.
A complementary line of work formulates optimization as bifurcation-based nonlinear Ising dynamics, exemplified by Toshiba's simulated bifurcation algorithm derived from the Quantum Bifurcation Machine with Kerr-nonlinear parametric oscillators~\cite{Goto2019,GotoQBM2019}, as well as more recent spin-dynamical frameworks based on stochastic Landau-Lifshitz-Gilbert dynamics~\cite{Chen2025}. These methods demonstrate that quantum-inspired approaches can efficiently tackle large-scale combinatorial optimization, with diverse applications~\cite{Luchnikov2024,Hao2022,Mugel2022,Layden2023,Wang2023,Zeng2024}.

Building on these quantum-inspired algorithmic advances, we consider optimization problems involving binary variables on classical hardware. \emph{Quadratic Unconstrained Binary Optimization} (QUBO) encompasses problems such as max-cut, graph partitioning, graph coloring, and spin-glass ground states~\cite{Luchnikov2024,Lucas2014}. Its constrained extension, \emph{Quadratic Constrained Binary Optimization} (QCBO), incorporates explicit linear equality and inequality constraints, thus spanning a much wider range of applications. These include finance and operations research (portfolio optimization, resource allocation, scheduling)~\cite{Egger2020}, chemistry and materials science (molecular structure prediction, docking, protein folding)~\cite{Pal2024,Koch2025}, and statistical physics~\cite{Mehta2015}.
A standard way to handle such constraints within QUBO-type formulations is via penalty terms~\cite{Choi2008}. However, this requires introducing continuous slack variables that convert inequality to equality constraints. The commonly adopted binary encoding for slack variables leads to a proliferation of auxiliary degrees of freedom that results in a substantial growth of the optimization space and limit scalability. 

Since solving QCBO problems exactly scales exponentially in the number of variables, practical approaches rely on physics-inspired heuristics that must balance expressivity against computational cost. Importantly, these methods are largely developed in the unconstrained (or penalty-augmented) QUBO setting. Among these, \emph{Local Quantum Annealing} uses product states for efficiency but neglects correlations entirely~\cite{Bowles2022QIA}. Conversely, \emph{Generalized spin coherent states} introduce richer correlations but at the cost of parameter growth~\cite{Guaita_2021,SchindlerDemler2022,FioroniSavona2025}, while tensor-network approaches increase expressivity through substantial computational overhead~\cite{Mugel2022,Luchnikov2024,Zhao2025}. A common limitation across these approaches is therefore the difficulty of representing non-local correlations while maintaining both scalability and fast computation.

In this Letter, we address these challenges by reformulating QCBO in terms of fermionic degrees of freedom, coupled to continuous variables capturing the constraints. The binary variables map to fermionic occupation numbers, while the antisymmetric structure of fermionic states naturally encodes exchange correlations within a Gaussian manifold, without requiring auxiliary entangling constructions. This recasts optimization as a ground-state search, which we solve using a fermionic Gaussian annealer. The resulting \emph{Bogoliubov-de Gennes–Slater determinant} (Gaussian) dynamics intrinsically captures exchange-induced entanglement while requiring only a quadratic number of variational parameters, in contrast to the exponentially large many-body Hilbert space. {Within the flow-equation formalism (discussed later),} unlike spin-coherent approaches that generate correlations through additional structures such as flux attachment~\cite{Guaita_2021,SchindlerDemler2022}, the fermionic Gaussian manifold encodes non-local correlations directly in its algebraic structure, yielding a favorable lower order polynomial scaling. 
We incorporate linear inequality constraints through continuous slack variables treated classically within the annealing process, yielding a coupled discrete–continuous optimization problem. The resulting dynamics jointly evolve fermionic (binary) and continuous degrees of freedom, providing a natural extension from QCBO to \emph{mixed-binary quadratic programming} (MBQP). Unlike conventional binary encodings of slack variables, this approach avoids the proliferation of auxiliary binary degrees of freedom required for discretization. Using these two approaches, we develop an efficient imaginary-time annealing scheme for constrained problems. We benchmark Constrained Fermionic Gaussian Annealing (C-FGA) method on representative QCBO instances, analyze its scaling behavior relative to Gurobi~\cite{Gurobi}, and conclude with a discussion of implications to Rydberg atom arrays ~\cite{Browaeys2020,Scholl2021,Ebadi2022,GonzalezCuadra2023,Bluvstein2023,Jordan1928,Bravyi2002} and cavity QED systems~\cite{Feng2017FermiCavity,Brantut2021PairPolaritons,baumgartner2025quantumsimulationsachdevyekitaevmodel}.

\begin{figure}[t]
\centering
\includegraphics[width=\columnwidth]{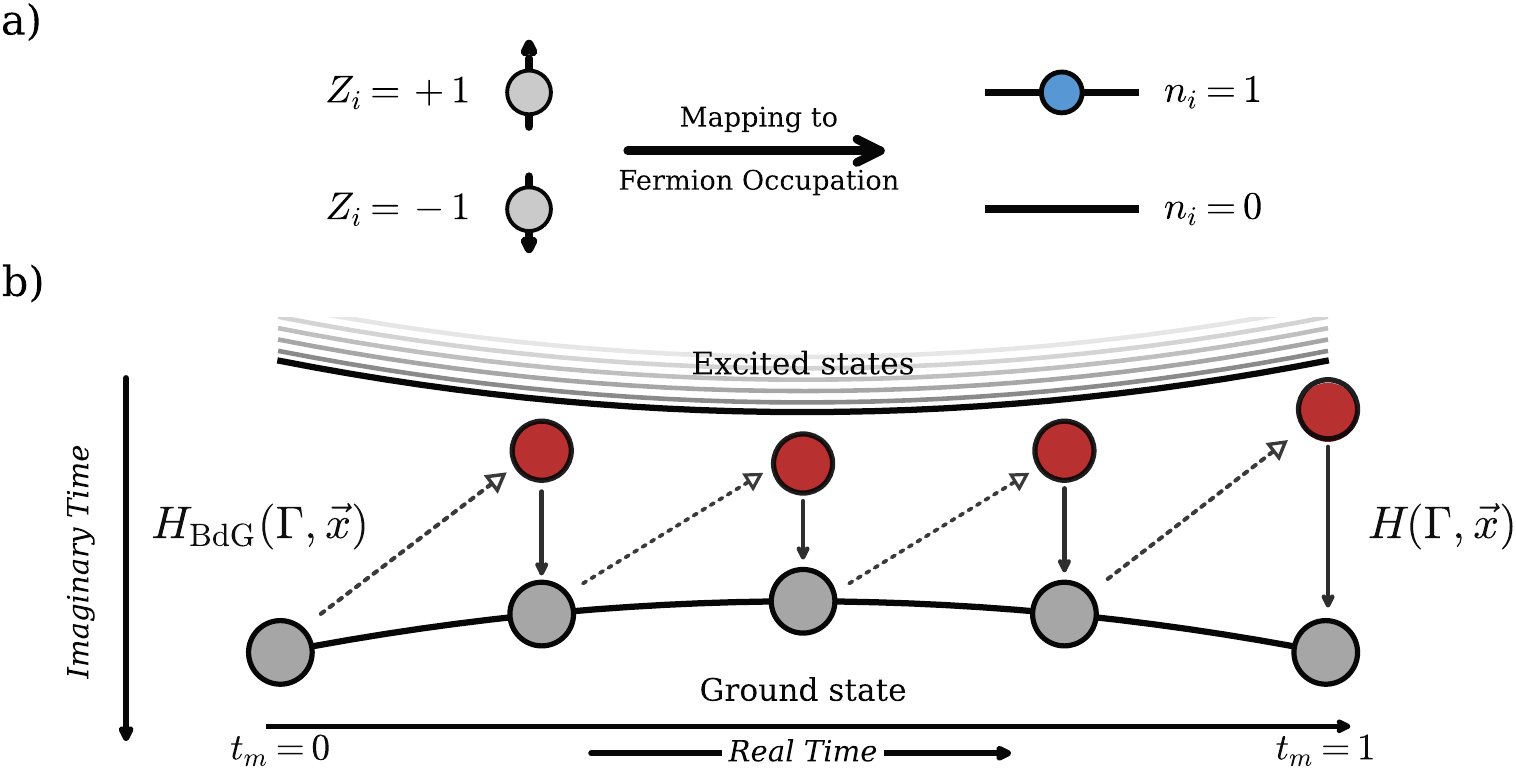}
\caption{Schematic of imaginary-time quantum annealing protocol.
(a) Spin variables are mapped to fermionic occupations.
(b) The system,described by covariance matrix $\Gamma$ encoding fermionic degrees of freedom and $\vec{x}$ encoding continous slack variables, evolves  from an initial state at real time $t_m=0$, remaining as close as possible to the ground state manifold (grey circles). As real time $t_m$ progresses, excited states (red circles) relax toward the ground state via imaginary-time evolution (solid arrows). The horizontal axis represents the annealing schedule parameter controlling the interpolation between the initial and final Hamiltonians.}
\label{fig:annealing_schematic}
\end{figure}

\pheader{Modelling of QCBO problems}
We use a hybrid annealing scheme based on a fermionic Gaussian ansatz (FGA). The optimization problem is mapped to a ground-state search, with binary variables represented as fermionic occupation numbers (see Fig.~\ref{fig:annealing_schematic}a) and constraints represented by classical variables. The variational state is restricted to Gaussian states, enabling efficient energy evaluation via Wick’s theorem~\cite{Wick50}. The annealing procedure interpolates between a random Bogoliubov-de Gennes (BdG) mixer Hamiltonian, and a self-consistent problem Hamiltonian encoding the QCBO objective. At each real-time step of the schedule (Fig.~\ref{fig:annealing_schematic}b), the state is relaxed with a long imaginary-time flow projected onto the Gaussian manifold. In what follows, we describe each component of the method in detail: the FGA and its covariance matrix parametrization, the problem and mixer Hamiltonians, the initialization of the variational state, and the derivation of the coupled flow equations for fermionic degrees of freedom and the continuous slack variables. 

\pheader{Fermionic Gaussian Ansatz } The central object of the FGA is the fermionic covariance matrix, which encodes all correlations described by the variational state. We consider a fermionic Gaussian state of the form
\begin{equation}
\ket{\psi_{GS}}
= U_{\mathrm{GS}} \ket{\mathrm{ref}}
= \exp\!\left( \frac{i}{4} \, \mathbf{A}^\mathrm{T} \, \xi \, \mathbf{A} \right)
\ket{\mathrm{ref}},
\label{eqn:gsum}
\end{equation}
where $\ket{\mathrm{ref}}$ is a reference vacuum state, $\xi$ is a 
Hermitian and antisymmetric (thus imaginary) matrix of variational parameters 
($\xi = \xi^\dagger$, $\xi^\mathrm{T} = -\xi$), and $\mathbf{A}$ is a 
vector of Majorana operators defined via the fermionic creation and 
annihilation operators as
\begin{equation}
a_{1,j} = c_j^\dagger + c_j,
\qquad
a_{2,j} = i \left( c_j^\dagger - c_j \right),
\end{equation}
satisfying the canonical anticommutation relations 
$\{ a_{\alpha,i}, a_{\beta,j} \} = 2 \, \delta_{\alpha\beta} \, \delta_{ij}$.
The variational state is fully characterized by the fermionic covariance 
matrix
\begin{equation}
    \Gamma = \langle \psi_{GS} \vert \mathbf{C}\mathbf{C}^{\dagger}
    \vert \psi_{GS}\rangle,
\end{equation}
defined in the complex fermionic basis $\mathbf{C} = (c, c^{\dagger})^T$.
A key advantage of the FGA is that all 
multi-point correlators reduce to products of two-point functions via 
Wick's theorem, so that the full state is parametrized by only 
$\mathcal{O}(L^2)$ independent entries of $\Gamma$, where $L$ is the system size, making the variational 
manifold both expressive and computationally tractable.

\pheader{Constrained QUBO } We now introduce a QUBO problem with linear inequality constraints (QCBO), described by the Hamiltonian (see SM-\ref{sec:sm_mapping}),
\begin{equation}
\begin{split}
    H = &\sum_{i,j} J_{ij} Z_i Z_j
    + \sum_i h_i Z_i\\
    &+ \sum_\alpha \lambda_\alpha \left( \sum_j A_{\alpha j} Z_j - B_\alpha + x_\alpha^2 \right)^2,
    \label{eq:cqubo}
\end{split}
\end{equation}
where $Z_i\in\{\pm1\}$ are Ising variables and $J_{ij}$ are general coupling elements. The last term imposes the linear inequalities $\sum_j A_{\alpha j} Z_j \le B_\alpha$ through nonnegative slack variables $x_\alpha^2$. Constraint violations are penalized by $\lambda_\alpha>0$, while the unconstrained limit is recovered for $\lambda_\alpha=0$. To map the spin problem onto fermionic degrees of freedom, the Ising 
variables are related to fermionic occupation numbers via 
$Z_i = 2n_i - 1$, $n_i \in \{0,1\}$. Under this mapping the energy  functional becomes
\begin{equation}
E(\vec{n}, \vec{x}) = \sum_{ij} V_{ij} n_i n_j 
+ \sum_j \bar{\mu}_j(\vec{x})\,n_j + E_1(\vec{x}) + E_0,
\label{eq:e_x}
\end{equation}
with effective interaction $V_{ij}$, a chemical 
potential $\bar{\mu}_j(\vec{x})$ that couples the fermionic occupations 
to the slack variables, and constants $E_0$, $E_1(\vec{x})$ that are 
independent of the fermionic occupations. Within the FGA, the energy expectation of Eq.~\eqref{eq:e_x} is evaluated via Wick’s theorem, reducing all four-point correlators to products of two-point functions encoded in $\Gamma$. This yields a closed-form energy functional $E_p[\Gamma,\vec{x}]$ (see SM-\ref{sec:sm_transformations} for details), where the energy depends explicitly on $\Gamma$, making the effective Hamiltonian self-consistent and updated at each step of the imaginary-time flow.

\begin{figure*}[t]
\centering
\begin{minipage}{0.48\textwidth}
    \centering
    \includegraphics[width=\linewidth]{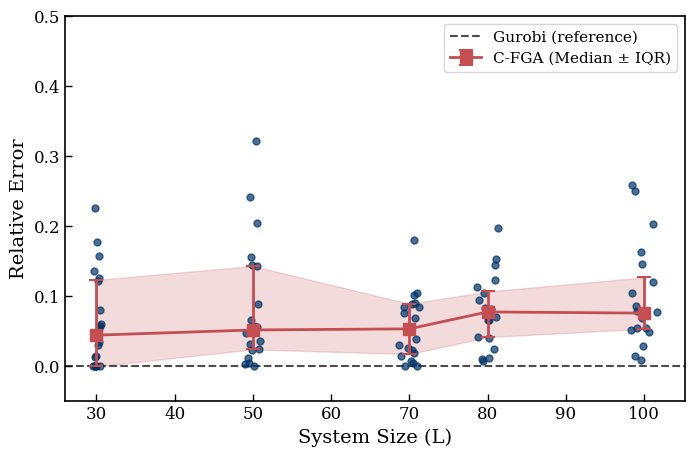}
    \\[2pt] (a)
\end{minipage}
\hfill
\begin{minipage}{0.5\textwidth}
    \centering
    \includegraphics[width=\linewidth]{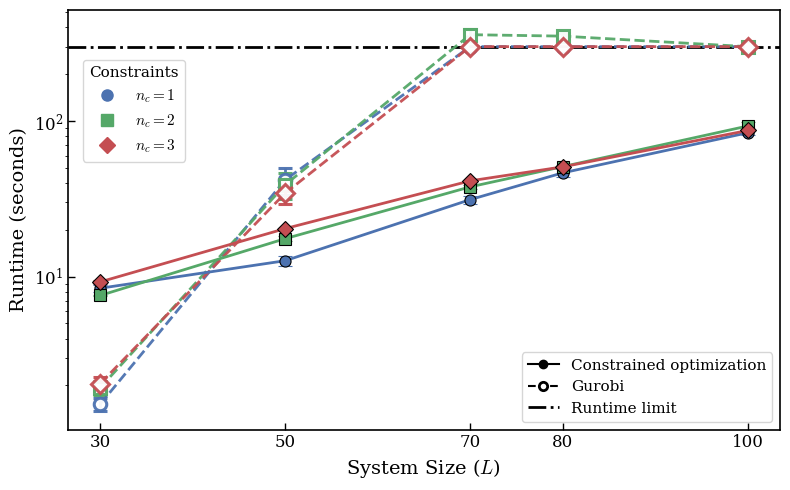}
    \\[2pt] (b)
\end{minipage}

\vspace{0.75em}

\begin{minipage}{0.48\textwidth}
    \centering
    \includegraphics[width=\linewidth]{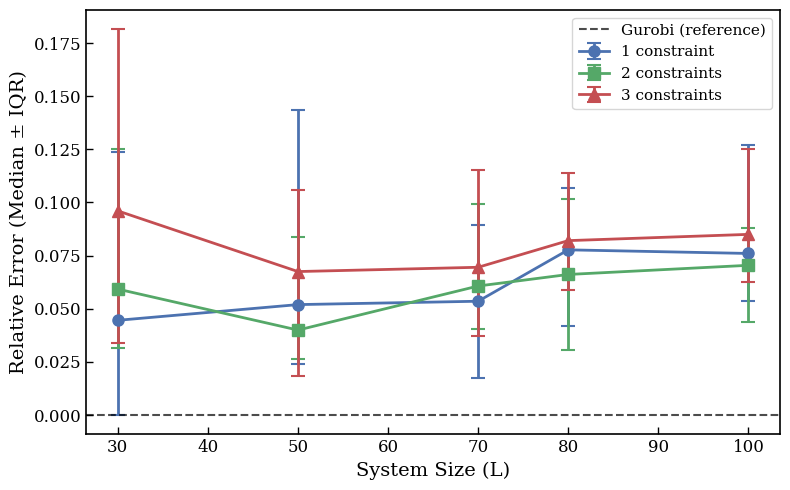}
    \\[2pt] (c)
\end{minipage}
\hfill
\begin{minipage}{0.48\textwidth}
    \centering
    \includegraphics[width=\linewidth]{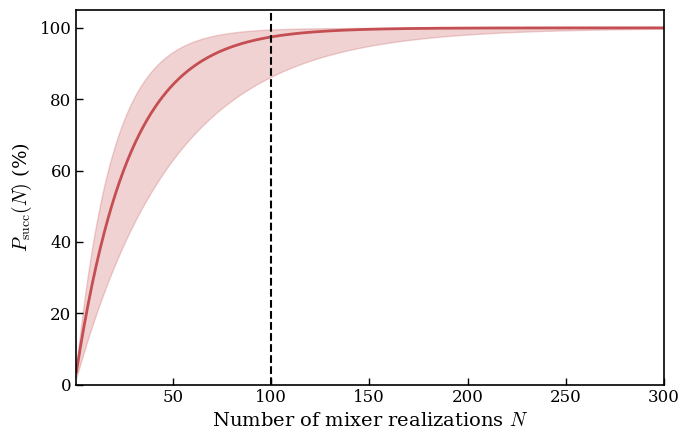}
    \\[2pt] (d)
\end{minipage}
\caption{
Single- and multiple-constraint performance.
(a) Relative error versus system size for a single constraint, showing median $\pm$ IQR (red line and shaded region) with individual seeds (navy); the error remains approximately constant with $L$.
(b) Runtime comparison for multiple constraints: Gurobi (empty dashed) remains limited by super-polynomial scaling and timeouts, whereas C-FGA (filled solid) maintains polynomial scaling with minimal dependence on the number of constraints.
(c) Median error $\pm$ IQR for multiple constraints ($n_c = 1,2,3$), showing only mild degradation with constraint count and weak dependence on system size.
(d) Probability of obtaining a solution within $5\%$ of the constrained optimum as a function of the number of sampled mixer seeds $N$. With a single mixer realization, the success probability is $p = 3.60\% \pm 0.83\%$. Sampling $N = 100$ mixer realizations (dashed line) yields a $97.44\%$ probability of obtaining a near-optimal solution, demonstrating that $\mathcal{O}(100)$ runs suffice to solve this hard constrained instance with high confidence. The shaded region denotes the $95\%$ confidence interval propagated from the uncertainty in $p$.
}
\label{fig:combined_constraints}
\end{figure*}

\pheader{Annealing protocol } To initialize the annealing process, we define a Hermitian BdG mixer Hamiltonian,
\begin{equation}
    \begin{split}
        H_{\mathrm{BdG}} &= \sum_{j > i} \left(t_{ij} \, c_i^\dagger c_j + \mathrm{h.c.} \right) +\sum_i \mu_i c^\dagger_i c_i\\
        & + \sum_{i \neq j}
\left( \Delta_{ij} \, c_i^\dagger c_j^\dagger + \mathrm{h.c.} \right),
\label{eq:mixerham}
    \end{split}
\end{equation}
where $t_{ij}$ are hopping amplitudes, $\Delta_{ij}$ are pairing amplitudes forming an antisymmetric matrix, and $\mu_i$ are on-site chemical potentials. The parameters of this mixer are drawn randomly from a general complex Gaussian distribution and kept fixed throughout the annealing, serving as a problem-independent initial driver. No mixing Hamiltonian is defined for the slack variables $x_i$ which are treated classically. The BdG mixer preserves Gaussianity throughout annealing and, via its random initialization, enables broad exploration of the fermionic Fock space. 
The total Hamiltonian at annealing parameter $t_m \in [0,1]$ is defined as the linear interpolation
\begin{equation}
H(t_m;\Gamma,\vec{x})
= (1 - t_m)\, \tilde{h}_m(\Gamma)
+ t_m\, \tilde{h}_p(\Gamma,\vec{x}),
\end{equation}
where $\tilde{h}_m(\Gamma)$ is the fixed random BdG mixer and $\tilde{h}_p(\Gamma,\vec{x})$ is the self-consistent problem Hamiltonian evaluated at the current state $(\Gamma,\vec{x})$ (see SM-\ref{sec:sm_transformations} for details). The annealing proceeds over a discrete sequence of values $t_m \in [0,1]$: at each fixed $t_m$, the covariance matrix $\Gamma$ and the slack variables $\vec{x}$ are evolved jointly under imaginary-time flow (or gradient descent for the latter) until convergence (for details see Eq.~\eqref{eq:coupled_flow} below), and the converged state is then used as the initial condition for the next value of $t_m$. The overall procedure can be viewed as a continuation scheme built from successive local imaginary-time relaxations, each step reducing the energy and progressively steering the system toward the ground state of the current interpolating Hamiltonian.
{An adaptive step-size controller monitors the norm of the change in $(\Gamma,\vec{x})$ between successive imaginary-time steps and adjusts the increment $\Delta t_m$ accordingly, increasing it when convergence is rapid and decreasing it when the state is changing quickly.}  The initial state at $t_m=0$ is a Gaussian state corresponding to the ground state of the BdG mixer Hamiltonian. Since the BdG evolution preserves fermion parity (fermion number modulo 2), both parity sectors are evolved independently and the lower-energy solution is retained (see SM-\ref{sec:parityinit}). 
\pheader{Flow equations} We now describe the flow equations for the variational parameters in the FGA, which are derived by 
applying the imaginary-time variational principle to the 
ansatz. The key step is to project the exact imaginary-time 
Schr\"{o}dinger equation $\partial_\tau \ket{\psi} = -\left(\hat{H} - \langle\hat{H}\rangle\right)\ket{\psi}$
onto the tangent space of the Gaussian variational manifold. 

For the constrained problem, the slack variables evolve simultaneously according to a gradient flow derived from the $x_\alpha$-dependent part of the energy functional, yielding
the complete 
coupled system at fixed $t_m$,
\begin{equation}
\begin{aligned}
\frac{d\Gamma}{d\tau}
= & H(t_m;\Gamma,\vec{x})\,\Gamma
+ \Gamma\,H(t_m;\Gamma,\vec{x})\\
&- 2\,\Gamma\,H(t_m;\Gamma,\vec{x})\,\Gamma,
\\[6pt]
\frac{d x_\alpha}{d\tau}
&= -4\,t_m\,\lambda_\alpha\,x_\alpha \\
&\times\!\left[\sum_j A_{\alpha j}
\bigl(2\,\Gamma_{j+L,j+L} - 1\bigr)
+ x_\alpha^2 - B_\alpha\right].
\end{aligned}
\label{eq:coupled_flow}
\end{equation}
After adaptive convergence at each $t_m$, the resulting $(\Gamma, \vec{x})$ serves as the initial condition for the next annealing step. Once the full annealing schedule has been completed at $t_m = 1$, the classical spin configuration is reconstructed by rounding the fermionic occupations,
\begin{equation}
Z_i = 2\,\mathrm{round}(n_i) - 1, 
\qquad n_i = \Gamma_{i+L,i+L},
\end{equation}
and the final energy is evaluated classically. The solution with the lower energy between the even- and odd-parity sectors is returned as the output of the algorithm. The detailed derivation of these flow equations from the imaginary-time variational principle is presented in detail in SM-\ref{sec:sm_constrained_flow}.

\pheader{Results} Having established the complete algorithmic framework, we now turn to evaluating its performance on constrained optimization problems. We benchmark the C-FGA algorithm against Gurobi, an industry-standard mixed-integer optimizer, on randomly generated QCBO problems\cite{Gurobi}. Each instance consists of a coupling matrix $J \in \mathbb{R}^{L \times L}$ with Gaussian-distributed entries normalized by $1/\sqrt{L}$, subject to $n_c$ linear constraints $\sum_j A_{\alpha j} Z_j \le B_\alpha$. {The constrained instances parameterized by $A_{\alpha j},~B_\alpha$ are constructed from random linear inequalities, which are added to the QUBO cost function as a quadratic penalty term. The Lagrange multipliers $\lambda_\alpha$ scales as $1/\sqrt{L}$, same as the couplings $J_{ij}$}, yielding feasible regions that alter the optimization landscape. For each system size $L$ and constraint count, we generate $20$ independent coupling matrices corresponding to different problem instances using different random seeds, ensuring statistical reliability of our comparisons. It is crucial to note, that we use the same mixer Hamiltonian in Eq.~\eqref{eq:mixerham} for all problem instances, thereby keeping all other parameters fixed while evaluating how the method performs across different instances and enabling a fair comparison for cases with either single or multiple inequality constraints.

We first examine the single-constraint regime to establish baseline performance. Figure~\ref{fig:combined_constraints}(a) shows the relative energy error $(E_{\text{C-FGA}} - E_{\text{Gurobi}})/|E_{\text{Gurobi}}|$ as a function of system size, {at optimally chosen $\lambda_\alpha$ (more details on $\lambda_\alpha$ dependence later).} The median error remains below $10\%$ across all system sizes ($L = 30$–$100$), with a narrow interquartile range (IQR) and tightly clustered individual realizations, indicating strong statistical consistency. Importantly, the error exhibits weak systematic growth with $L$, remaining approximately $5 - 8\%$ throughout, which signals favorable scaling toward larger system sizes. Comparison of the blue solid and dashed curves in Figure~\ref{fig:combined_constraints}(b) highlights the run-time advantage of C-FGA with respect to the Gurobi solver. Gurobi’s runtime (blue empty dashed) grows rapidly and reaches the imposed 300-second limit by $L=70$, while C-FGA maintains polynomial scaling {(bounded by $O(L^{3})$, see SM)} and completes all instances within 100 seconds up to $L=100$ (blue filled solid). This growing separation suggests that, for large problem sizes, C-FGA can provide approximate solutions substantially faster than optimization via Gurobi, offering a favorable trade-off between solution quality and computational cost. We will later comment on how the relative error can further be reduced by sampling over the initial mixer Hamiltonian.

We now turn to problems with multiple inequality constraints. Figure~\ref{fig:combined_constraints}(c) shows that increasing the constraint count leads only to a modest degradation in solution quality: the median error rises from $\sim 5\%$ for one constraint to $\sim 8\%$ for three constraints at $L=100$. Crucially, the weak dependence on system size observed in the single-constraint case persists, indicating that the favorable scaling of C-FGA extends to problem settings with multiple constraints. The runtime trends in Fig.~\ref{fig:combined_constraints}(b) mirror the single-constraint case and are largely insensitive to constraint number. Gurobi remains limited by super-polynomial growth and consistently reaches the 300-second cutoff, whereas C-FGA retains polynomial scaling. As a result, C-FGA continues to solve all instances within 100 seconds at $L=100$, demonstrating robust scalability with respect to both system size and constraint complexity.
Recalling that all results reported here use a single realization of the random BdG mixer in Eq.~\eqref{eq:mixerham}, additional improvements can be obtained by sampling multiple mixer realizations and retaining the lowest-energy solution. For a representative multiple-constrained instance, Fig.~\ref{fig:combined_constraints}(d) shows that the probability of obtaining a solution within $5\%$ of the constrained Gurobi optimum is
$1-(1-p)^N$, where $p=3.60\%\pm0.83\%$ is estimated from $500$ mixer realizations. While the fixed mixer realization used throughout this work yields a relative error of $\sim15.1\%$ for this instance, sampling $N=100$ realizations increases the probability of achieving, a relative error below $5\%$, to $97.4\%$. This demonstrates that $\mathcal{O}(100)$ mixer realizations are sufficient to solve even hard constrained instances with high confidence for the system sizes considered.

\begin{figure}[t]
\centering
\includegraphics[width=1.0\columnwidth]{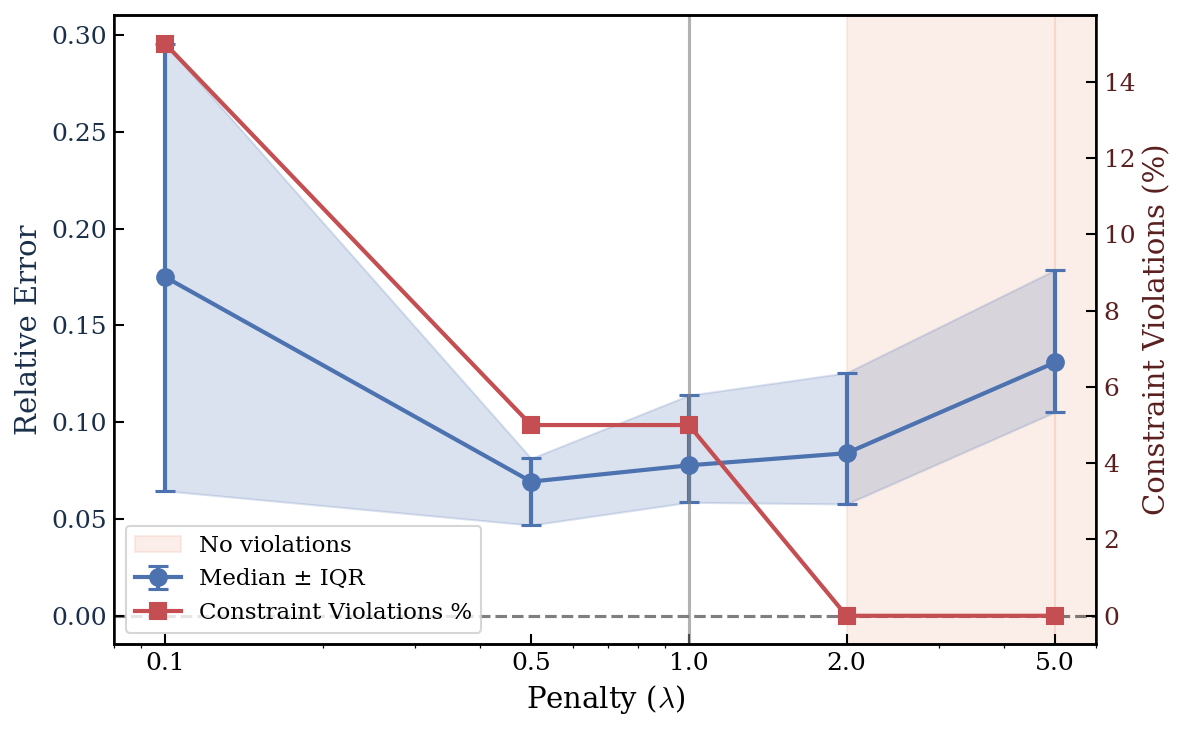}
\caption{Penalty parameter optimization for $L=80$, and three constraints. Blue (left axis): median relative error $\pm$ IQR. Red (right axis): constraint violation frequency. The peach shaded region indicates the constraint-satisfying regime. Optimal performance occurs at $\lambda \sim 1$--2, where constraints are satisfied without compromising solution quality. The gray line marks our default choice $\lambda \sim \|J\| \cdot (n_c/L)$.}
\label{fig:penalty}
\end{figure}
Finally, we  address the role of the constraint penalty strength, controlled by the Lagrange multiplier $\lambda$ in the rightmost term of Eq.~\eqref{eq:cqubo}, which introduces a fundamental trade-off between objective optimization and constraint satisfaction. Figure~\ref{fig:penalty} characterizes this balance for $L=80$ with 3 constraints. At insufficient penalty strength ($\lambda < 1$), constraints are frequently violated ($15\%$ of instances at $\lambda = 0.1$) as the algorithm prioritizes energy minimization over feasibility. Conversely, excessive penalty ($\lambda > 2$) eliminates violations entirely (peach shaded region) but degrades solution quality, increasing the median error as the algorithm over-commits resources to constraint satisfaction at the expense of the objective function. An optimal regime emerges at intermediate values $\lambda \sim 1-2$, where constraints are reliably satisfied (very low violations) while maintaining near-minimal energy error. Our default parameterization $\lambda = \|J\| \cdot (n_c/L)$, used throughout the preceding results, yields $\lambda \sim 1$ in this normalization (gray vertical line) and lies squarely within this optimal window. We note that, in general, the optimal value of $\lambda$ is problem and system size dependent. 

\pheader{Discussion} We have introduced a fermionic Gaussian framework for constrained quadratic optimization combining a spin-to-fermion encoding, an efficient variational ansatz, and a hybrid annealing scheme. By formulating QUBO and its constrained extensions directly in fermionic degrees of freedom, C-FGA avoids spin-to-fermion mapping overhead and operates within a compact covariance-matrix representation. The resulting method balances expressivity and efficiency, showing robust performance across system sizes and constraint counts while retaining polynomial scaling. Benchmark results on constrained problems compared to Gurobi, indicate that the method provides a practical alternative in regimes where exact solvers become computationally expensive.

A central feature of this work is the use of the FGA as a minimal yet entangled manifold, though this choice of ansatz is not a limitation. More expressive variational families that extend beyond Gaussian states—such as those incorporating controlled non-Gaussian corrections, higher-order cumulants, or variational circuit augmentations—offer a clear path toward improving solution quality. These extensions are relevant both for classical simulation, where they increase representational power, and for quantum hardware implementations, where non-Gaussian operations correspond to genuine many-body interactions and entangling gates. In this sense, the present approach can be viewed as a computationally efficient baseline within a broader hierarchy of fermionic optimization methods.

The performance of the algorithm also depends on several tunable components, including the random initialization of the BdG mixer Hamiltonian, the annealing schedule, the total imaginary-time evolution, adaptive step-size control, and the choice of penalty parameters for constraint enforcement. While we have adopted physically motivated defaults, systematic optimization of these hyperparameters is likely to yield significant improvements, and is left for future investigation. Techniques such as reinforcement learning~\cite{Mazyavkina2020} or Bayesian optimization~\cite{Shahriari2016} may provide promising avenues for navigating this high-dimensional parameter landscape.

In the present formulation, constraints are implemented via classical continuous slack variables. On hybrid platforms such as cavity QED systems~\cite{Feng2017FermiCavity,Brantut2021PairPolaritons,baumgartner2025quantumsimulationsachdevyekitaevmodel} supporting additional quantum modes (e.g. bosonic or phononic excitations), these slack variables could instead be promoted to quantum degrees of freedom, enabling fully quantum enforcement of constraints. This would lift the MBQP into a unified quantum setting with richer entanglement between discrete and continuous sectors and potential new algorithmic paradigms beyond classical–quantum hybrids.

\begin{acknowledgments}
U.B. and M.S. are grateful for the financial support of the IBM Quantum Researcher Program. U.B., F.M., Y.Q., and E.D. acknowledges financial support from the Swiss National Science Foundation
(SNSF) through project No.~200021\_212899,  the SNSF Sinergia grant CRSII–222792, the Swiss State Secretariat for
Education, Research and Innovation (SERI) under contract No.~UeM019-1, and
NCCR SPIN, a National Centre of Competence in Research funded by the Swiss
National Science Foundation (grant No.~225153). L.F. and V.S. acknowledge support from the Swiss National Science Foundation through Projects No. 200020\_215172, 200021-227992, and 20QU-1\_215928, and as a part of NCCR SPIN (grant number 225153). U.B. and F.M. would also like to acknowledge useful discussions with O. Malyshev, S. Chattopadhyay, L. Skolc and I. Tavernelli.
\end{acknowledgments}



%

\newpage

\section{Supplemental Material}

\subsection{The Constrained Problem}
\label{sec:sm_constrained}
We consider a quadratic unconstrained binary optimization (QUBO) problem described by the Hamiltonian 
\begin{equation}
    \begin{aligned}
    H = \sum_{i,j} &J_{ij} Z_i Z_j
        + \sum_i h_i Z_i \\
        &+ \sum_\alpha \lambda_\alpha \left( \sum_j A_{\alpha j} Z_j - B_\alpha + x_\alpha^2 \right)^2 ,
        \label{eqn:qcbo}
    \end{aligned}
\end{equation}
where \(Z_i \in \{\pm 1\}\) are Ising spin variables.
The last term enforces a set of linear inequality constraints of the form
\begin{equation}
\sum_j A_{\alpha j} Z_j - B_\alpha \leq 0 .
\end{equation}
Each inequality constraint is converted into an equality constraint by introducing a continuous slack variable which is required to be non-negative. This condition is enforced by parametrizing the slack variable as \(x_\alpha^2\). Typically, the slack variables are mapped to binary variables, incorporated into the problem Hamiltonian, via penalty terms, thus converting QCBO to a QUBO problem \cite{kanatbekova2025qubitefficientquboformulationconstrained,AlejandroMontanez2024}. In this work, we keep the slack variables as continuous.
The penalty parameters \(\lambda_\alpha > 0\) must be carefully chosen to be sufficiently large to energetically suppress violations of the constraints, yet competitive enough not to make the main QUBO objective irrelevant. The coupling matrix $J$ for the random Ising problem is generated as a symmetric matrix with elements drawn from a normal distribution. Specifically, we first sample
\[J_{ij} \sim \mathcal{N}(0,1)\]
independently for all \(i,j\), and then symmetrize it via
\[J \gets \frac{1}{2}\,(J + J^\mathrm{T}) \, / \sqrt{L},\]
where \(L\) is the number of spins. This ensures that \(J\) is symmetric, with entries scaled by \(1/\sqrt{L}\) to maintain an extensive energy scaling in the thermodynamic limit. Sparse choices of $J$ are also possible.

\subsection{Mapping from Spins to Fermions}
\label{sec:sm_mapping}
The spin variables are mapped to fermion occupation numbers via  
\begin{equation}
Z_i = 2n_i - 1; ~~n_i \in \{0,1\},
\end{equation}
so that the energy function in Eqn.~\eqref{eqn:qcbo} becomes,
\begin{equation} 
    E(\vec{n}, \vec{x}) = \sum_{ij} V_{ij} n_i n_j + \sum_j\bar{\mu}_jn_j + E_1(\vec{x}) + E_0,
\label{eq:energy_fermionization}
\end{equation}
with the effective parameters,
\begin{align}
{V}_{ij} &= 4\left(J_{ij} + \sum_\alpha \lambda_\alpha A_{\alpha i} A_{\alpha j}\right),\\
\bar{\mu}_j (\vec{x}) &= -\sum_i V_{ij} + 4\sum_\alpha\lambda_\alpha A_{\alpha j} (x_\alpha^2 - B_\alpha) + 2h_j,\\
E_0 &= \sum_{ij}\left(J_{ij} +\sum_\alpha \lambda_\alpha A_{\alpha i} A_{\alpha j}\right) - \sum_j h_j,\\
E_1 (\vec{x}) &= \sum_\alpha \lambda_\alpha (x_\alpha^2 - B_\alpha)^2 - \sum_{\alpha} 2 \lambda_\alpha \left(\sum_j A_{\alpha j}\right)(x_\alpha^2 - B_\alpha)
\end{align}
where $V_{ij}$ captures interaction between fermions, $\bar \mu_j$ serves as the chemical potential, and $E_0$ is a constant independent of the slack variables $\vec{x}$ whereas $E_1(\vec{x})$ is a slack dependent constant independent of fermionic occupations $\vec{n}$.

\subsection{The Mixing Hamiltonian}
\label{sec:sm_mixing}
Since we will be following an annealing-based scheme for the fermions, we also define a Bogoliubov–de Gennes (BdG) mixer Hamiltonian,
\begin{eqnarray}
H_{\mathrm{BdG}} &=& \sum_{j > i} \left(t_{ij} \, c_i^\dagger c_j + \mathrm{h.c.} \right) +  \sum_{i \neq j}
\left( \Delta_{ij} \, c_i^\dagger c_j^\dagger + \mathrm{h.c.} \right) \nonumber \\ 
&&+\sum_i \mu_i c^\dagger_i c_i,
\label{eqn:hammix}
\end{eqnarray}
where \(c_i^\dagger\) and \(c_i\) are fermionic creation and annihilation operators, \(t_{ij}\) denotes the hopping amplitudes, and \(\Delta_{ij}\) represents the pairing terms in the anti-symmetric pairing matrix. 
We do not assume any mixing Hamiltonian for the slack variables.

\subsection{Imaginary-Time Evolution}
\label{sec:sm_imaginary}
We consider a normalized quantum state \(\ket{\psi(\tau)}\) parametrized by the imaginary-time coordinate \(\tau\),
\begin{equation}
\ket{\psi(\tau)} =
\frac{e^{-\hat H \tau}\ket{\psi(0)}}
{\sqrt{\bra{\psi(0)} e^{-2 \hat H \tau}\ket{\psi(0)}}},
\end{equation}
which is obtained via imaginary-time evolution under a time-independent Hamiltonian \(\hat H\), starting from a reference state \(\ket{\psi(0)}\).
Taking the derivative with respect to \(\tau\) yields the exact imaginary-time Schr\"odinger equation for the normalized state,
\begin{equation}
\partial_\tau \ket{\psi(\tau)}
= -\left( \hat H - \langle \hat H \rangle_\tau \right)\ket{\psi(\tau)},
\end{equation}
where the mean energy \(\langle \hat H \rangle_\tau = \bra{\psi(\tau)} \hat H \ket{\psi(\tau)}\).
This evolution takes place in the full Hilbert space and requires no further constraints.

Now suppose we restrict the state to a variational manifold
\(\{ \ket{\psi(\boldsymbol{\theta}(\tau))} \}\),
parametrized by a finite set of parameters
\(\boldsymbol{\theta} = (\theta_1, \theta_2, \ldots)\).
In this case, the time derivative of the state must lie within the tangent space of the variational manifold and can be expressed as
\begin{equation}
\partial_\tau \ket{\psi}
= \sum_\mu \dot{\theta}_\mu \ket{\partial_\mu \psi},
\qquad
\ket{\partial_\mu \psi} \equiv \frac{\partial}{\partial \theta_\mu} \ket{\psi}.
\end{equation}

However, the exact imaginary-time evolution direction $-\left( \hat H - \langle \hat H \rangle \right)\ket{\psi}$ is, in general, not contained within this tangent space. Therefore, one defines the variational imaginary-time evolution by projecting the exact evolution onto the tangent space,
\begin{equation}
\partial_\tau \ket{\psi}
= - \hat P \left( \hat H - \langle \hat H \rangle \right)\ket{\psi},
\label{eqn:proj_imag_flow}
\end{equation}
where \(\hat P\) denotes the projector onto the subspace spanned by the tangent vectors
\begin{equation}
\mathrm{span}\left\{ \ket{\partial_\mu \psi} \right\}.
\end{equation}

The projector can be written explicitly as
\begin{equation}
\hat P
= \sum_{\mu,\nu}
\ket{\partial_\mu \psi}
\left( G^{-1} \right)_{\mu\nu}
\bra{\partial_\nu \psi},
\label{eqn:proj1}
\end{equation}
where \(G_{\mu\nu}\) is the quantum geometric tensor (or metric),
\begin{equation}
G_{\mu\nu}
= \langle\partial_\mu \psi| \partial_\nu \psi\rangle. 
\end{equation}

This projected evolution corresponds to the imaginary-time time-dependent variational principle and ensures that the imaginary time flow dynamics remains confined to the chosen variational manifold. The mean energy,
\begin{equation}
    E(\tau) = \langle \hat{H}\rangle_{\tau}
    \label{eqn:Edef}
\end{equation}
can be shown to monotonically decrease and reach a minimum at $\tau \to \infty $~\cite{SHI2018245}.

\subsection{The Fermionic Gaussian Ansatz and The Flow Equations}
\label{sec:sm_flow_equations}

We consider a fermionic Gaussian ansatz (FGA) of the form
\begin{equation}
\ket{\psi_{GS}}
= U_{\mathrm{GS}} \ket{\mathrm{ref}}
= \exp\!\left( \frac{i}{4} \, \mathbf{A}^\mathrm{T} \, \xi \, \mathbf{A} \right)
\ket{\mathrm{ref}},
\label{eqn:gsum}
\end{equation}
where \(\ket{\mathrm{ref}}\) is the vacuum state, \(\xi\) is a Hermitian ($\xi = \xi^\dagger$) and antisymmetric ($\xi^\mathrm{T} = -\xi$) matrix, containing all the variational parameters, and 
\begin{equation}
\mathbf{A}
= \left(
a_{1,1}, \ldots, a_{1,L},
a_{2,1}, \ldots, a_{2,L}
\right)^{\mathrm{T}},
\end{equation}
is a column vector of Majorana operators, where \(L\) denotes the number of fermionic modes.
The Majorana operators associated with fermionic creation and annihilation operators \(c_j^\dagger\) and \(c_j\) are defined as
\begin{equation}
a_{1,j} = c_j^\dagger + c_j,
\qquad
a_{2,j} = i \left( c_j^\dagger - c_j \right),
\label{eqn:mrf}
\end{equation}
and satisfy the canonical anticommutation relations
\begin{equation}
\{ a_{\alpha,i}, a_{\beta,j} \}
= 2 \, \delta_{\alpha\beta} \, \delta_{ij},
\end{equation}
where \(\{\cdot,\cdot\}\) denotes the anticommutator.
We now derive the flow equations for the variational parameters by applying the imaginary-time projected evolution equation,
Eq.~\eqref{eqn:proj_imag_flow}, to the Gaussian ansatz.
The left-hand side of the flow equation is given by
\begin{equation}
\partial_\tau \ket{\psi_{\mathrm{GS}}}
= \left( \partial_\tau U_{\mathrm{GS}} \right) \ket{\mathrm{ref}} .
\end{equation}

Since the variational parameters are encoded in the matrix \(\xi(\tau)\), evaluating this derivative requires computing the derivative of an operator exponential with a time-dependent generator. This cannot be done by naive differentiation. Instead, we make use of the well-known integral identity
\begin{equation}
\partial_\tau e^{J(\tau)}
=
\int_0^1 \! du \;
e^{(1-u)J(\tau)}
\left( \partial_\tau J(\tau) \right)
e^{u J(\tau)},
\end{equation}
which is sometimes referred to as the Duhamel formula (or the Wilcox identity).
Applying this identity to the Gaussian unitary
\(
U_{\mathrm{GS}} = \exp\!\left( \tfrac{i}{4} \mathbf{A}^{\mathrm{T}} \xi \mathbf{A} \right)
\),
we obtain
\begin{widetext}
\begin{eqnarray}
\partial_\tau U_{GS} &=&
\partial_\tau \exp\!\left( \frac{i}{4} \, \mathbf{A}^{\mathrm{T}} \, \xi \, \mathbf{A} \right), \nonumber\\
&=&
\frac{i}{4} \int_0^1 du \,
e^{\frac{i}{4}\mathbf{A}^{\mathrm{T}} \, \xi \, \mathbf{A}}
e^{-i\frac{u}{4}\mathbf{A}^{\mathrm{T}} \, \xi \, \mathbf{A}}
\mathbf{A}^{\mathrm{T}} (\partial_\tau \xi) \mathbf{A}
e^{i\frac{u}{4}\mathbf{A}^{\mathrm{T}} \, \xi \, \mathbf{A}}
\nonumber \\ 
&=&
\frac{i}{4} \int_0^1 du \,
e^{\frac{i}{4}\mathbf{A}^{\mathrm{T}} \, \xi \, \mathbf{A}}
e^{-i\frac{u}{4}\mathbf{A}^{\mathrm{T}} \, \xi \, \mathbf{A}}
\mathbf{A}^{\mathrm{T}}
\left(
e^{i\frac{u}{4}\mathbf{A}^{\mathrm{T}} \, \xi \, \mathbf{A}}
e^{-i\frac{u}{4}\mathbf{A}^{\mathrm{T}} \, \xi \, \mathbf{A}}
\right)
(\partial_\tau \xi)
\left(
e^{i\frac{u}{4}\mathbf{A}^{\mathrm{T}} \, \xi \, \mathbf{A}}
e^{-i\frac{u}{4}\mathbf{A}^{\mathrm{T}} \, \xi \, \mathbf{A}}
\right)
\mathbf{A}
e^{i\frac{u}{4}\mathbf{A}^{\mathrm{T}} \, \xi \, \mathbf{A}}
\nonumber \\ 
&=&
\frac{i}{4} \int_0^1 du \,
e^{\frac{i}{4}\mathbf{A}^{\mathrm{T}} \, \xi \, \mathbf{A}}
\left(
e^{-i\frac{u}{4}\mathbf{A}^{\mathrm{T}} \, \xi \, \mathbf{A}}
\mathbf{A}^{\mathrm{T}}
e^{i\frac{u}{4}\mathbf{A}^{\mathrm{T}} \, \xi \, \mathbf{A}}
\right)
\left(
e^{-i\frac{u}{4}\mathbf{A}^{\mathrm{T}} \, \xi \, \mathbf{A}}
\partial_\tau \xi
e^{i\frac{u}{4}\mathbf{A}^{\mathrm{T}} \, \xi \, \mathbf{A}}
\right)
\left(
e^{-i\frac{u}{4}\mathbf{A}^{\mathrm{T}} \, \xi \, \mathbf{A}}
\mathbf{A}
e^{i\frac{u}{4}\mathbf{A}^{\mathrm{T}} \, \xi \, \mathbf{A}}
\right)
\nonumber \\
&=&
\frac{i}{4} \int_0^1 du \,
e^{\frac{i}{4}\mathbf{A}^{\mathrm{T}} \, \xi \, \mathbf{A}}
\left( \mathbf{A}^{\mathrm{T}} e^{-iu\xi} \right)
\left(\partial_\tau \xi \right)
\left(e^{iu\xi}\mathbf{A}\right)
\nonumber \\
&=&
\frac{i}{4}
e^{\frac{i}{4}\mathbf{A}^{\mathrm{T}} \, \xi \, \mathbf{A}}
\mathbf{A}^{\mathrm{T}}
\left[\int_0^1 du \, e^{-iu\xi} \partial_\tau \xi e^{iu\xi} \right]
\mathbf{A}
\nonumber \\
&=&
\frac{i}{4}
U_{GS}
\mathbf{A}^{\mathrm{T}}
\left[-i e^{-i\xi} \partial_\tau e^{i\xi} \right]
\mathbf{A}
\nonumber \\
&=&
\frac{1}{4}
U_{GS}
\mathbf{A}^{\mathrm{T}}
\left[ P^{\mathrm{T}} \left(\partial_\tau P\right) \right]
\mathbf{A}
\nonumber \\
&=& 
U_{GS} U_L
\label{eqn:eomlhs}
\end{eqnarray}
\end{widetext}
To simplify the derivative of the Gaussian unitary, we first insert resolutions of the identity in the form of unitaries and then use the fact that Gaussian unitaries act linearly on the Majorana operators. Since the derivatives of the variational parameter matrix \(\xi\) are \(c\)-numbers, they commute with these unitaries and remain unaffected. Using these observations, we have
\begin{widetext}
\begin{eqnarray}
e^{-i\frac{u}{4}\mathbf{A}^{\mathrm{T}} \xi \mathbf{A}} \,
\mathbf{A} \,
e^{i\frac{u}{4}\mathbf{A}^{\mathrm{T}} \xi \mathbf{A}}
&=& e^{iu\xi} \mathbf{A}, \\
e^{-i\frac{u}{4}\mathbf{A}^{\mathrm{T}} \xi \mathbf{A}} \,
\mathbf{A}^{\mathrm{T}} \,
e^{i\frac{u}{4}\mathbf{A}^{\mathrm{T}} \xi \mathbf{A}}
&=& \mathbf{A}^{\mathrm{T}} e^{-iu\xi}, \\
e^{-i\frac{u}{4}\mathbf{A}^{\mathrm{T}} \xi \mathbf{A}} \,
\partial_\tau \xi \,
e^{i\frac{u}{4}\mathbf{A}^{\mathrm{T}} \xi \mathbf{A}}
&=& \partial_\tau \xi, \\
\partial_\tau e^{i\xi} &=& \int_0^1 du \, e^{(1-u)i\xi}(i \partial_\tau \xi) e^{i u \xi} \nonumber\\
&=& i \partial_\tau e^{i\xi} \left[\int_0^1 du \, e^{-iu\xi} \partial_\tau \xi e^{iu\xi} \right], \\
P &=& e^{i\xi}, \\
P^{\mathrm{T}} &=& e^{-i\xi},\\
U_L &=& \frac{1}{4}
\mathbf{A}^{\mathrm{T}}
\left[P^{\mathrm{T}} \partial_\tau P \right]
\mathbf{A}
\end{eqnarray}
\end{widetext}
where $P^T$ can be evaluated using anti-symmetry of $\xi$ matrix and also note that this is different from the projector $\hat{P}$ in Eqn.~\eqref{eqn:proj1} we defined in the previous subsection.
Since \(\mathbf{A}^{\mathrm{T}} M \mathbf{A}\) is quadratic in Majoranas, it can be decomposed into a normal-ordered operator and a c-number contribution using the standard identity for Gaussian states:
\begin{equation}
\mathbf{A}^{\mathrm{T}} M \mathbf{A} = : \mathbf{A}^{\mathrm{T}} M \mathbf{A} : + \mathrm{Tr}[ M \, \gamma ],
\end{equation}
where \(: \cdot :\) denotes normal ordering, and \(\gamma\) is the covariance matrix of the Gaussian state,
\begin{equation}
\gamma = \frac{i}{2}\langle \psi_{GS} \vert [\mathbf{A}, \mathbf{A}^{\mathrm{T}}] \vert \psi_{GS}\rangle = P \, \Omega \, P^{\mathrm{T}},
\label{eqn:gamma}
\end{equation}
with \(\Omega\) the symplectic matrix in the Majorana basis.  The relation $\gamma = P\Omega P^{\mathrm{T}}$ can be established by first calculating the relation $U^{\dagger}_{GS} A U_{GS}$. The Majorana operators satisfy
\begin{equation}
\{A_m,A_n\}=2\delta_{mn},
\end{equation}
and $\xi$ is a Hermitian antisymmetric matrix, $\xi^{\mathrm T}=-\xi$.
Define the generator
\begin{equation}
K \equiv \frac{i}{4}\mathbf A^{\mathrm T}\xi \mathbf A
= \frac{i}{4}\sum_{m,n}\xi_{mn}A_mA_n .
\end{equation}

We wish to compute the adjoint action
\begin{equation}
U_{\mathrm{GS}}^\dagger A_\ell U_{\mathrm{GS}}
= e^{-K}A_\ell e^{K}.
\end{equation}

Using the Baker–Campbell–Hausdorff expansion,
\begin{equation}
e^{-K}A_\ell e^{K}
= A_\ell + [A_\ell,K]
+ \frac{1}{2!}[[A_\ell,K],K]
+ \cdots ,
\end{equation}
we first evaluate the commutator
\begin{align}
[A_\ell,K]
&= \frac{i}{4}\sum_{m,n}\xi_{mn}[A_\ell,A_mA_n] \\
&= \frac{i}{4}\sum_{m,n}\xi_{mn}
\left(\{A_\ell,A_m\}A_n - A_m\{A_\ell,A_n\}\right) \\
&= \frac{i}{2}\sum_n \xi_{\ell n}A_n
- \frac{i}{2}\sum_m \xi_{m\ell}A_m .
\end{align}
Using antisymmetry of $\xi$, $\xi_{m\ell}=-\xi_{\ell m}$, this simplifies to
\begin{equation}
[A_\ell,K]
= i\sum_n \xi_{\ell n}A_n
= i(\xi\mathbf A)_\ell .
\end{equation}

Applying the same computation recursively,
\begin{align}
[[A_\ell,K],K] &= -(\xi^2\mathbf A)_\ell, \\
[[[A_\ell,K],K],K] &= -i(\xi^3\mathbf A)_\ell, \\
&\;\vdots
\end{align}

Substituting into the BCH series yields
\begin{widetext}
\begin{align}
e^{-K}A_\ell e^{K}
&= \sum_{m}
\left(
\delta_{\ell m}
+ i\xi_{\ell m}
- \frac{1}{2!}(\xi^2)_{\ell m}
- \frac{i}{3!}(\xi^3)_{\ell m}
+ \cdots
\right)A_m \\
&= \sum_m (e^{i\xi})_{\ell m} A_m .
\end{align}
\end{widetext}

In vector form, this gives
\begin{equation}
\boxed{
U_{\mathrm{GS}}^\dagger\,\mathbf A\,U_{\mathrm{GS}}
= P\,\mathbf A,
\qquad
P \equiv e^{i\xi}.
}
\label{eqn:udau}
\end{equation}

Since $\xi$ is real and antisymmetric, $P$ is a real orthogonal matrix,
$P\in SO(2N)$, and the Majorana anticommutation relations are preserved. We use this to calculate, 
\begin{eqnarray}
    \gamma &=& \frac{i}{2}\langle \psi_{GS} \vert [\mathbf{A}, \mathbf{A}^{\mathrm{T}}] \vert \psi_{GS}\rangle \nonumber\\
    &=& \frac{i}{2}\langle ref \vert U^{\dagger}_{GS} [\mathbf{A}, \mathbf{A}^{\mathrm{T}}] U_{GS} \vert ref\rangle \nonumber\\
    &=& P\left(\frac{i}{2}\langle ref \vert [\mathbf{A},\mathbf{A}^{\mathrm{T}}]  \vert ref\rangle\right) P^{\mathrm{T}} \nonumber\\
    &=& P \Omega P^{\mathrm{T}}
\end{eqnarray}
where $\Omega = \frac{i}{2}\langle ref \vert[\mathbf{A},\mathbf{A}^{\mathrm{T}}]  \vert ref\rangle$ with the use of Majorana anti-commutation relations becomes,
\begin{equation}
\Omega =
\begin{pmatrix}
0 & -\mathbb{I}_{L} \\
\mathbb{I}_{L} & 0
\end{pmatrix},
\label{eqn:Omega}
\end{equation} 
which is a \(2L \times 2L\) matrix, where \(L\) denotes the system size. With respect to the FGA, the covariance matrix $\gamma$ in the Majorana representation specified by $\mathbf{A}$ is defined as,
\begin{equation}
    \gamma_{ij} = \frac{i}{2}\langle \psi_{GS}\vert [A_i,A_j]\vert \psi_{GS}\rangle
\end{equation}
This can be related to the complex fermionic covariance matrix 
\begin{equation}
    \Gamma_f = \langle \psi_{GS} \vert CC^{\dagger}\vert \psi_{GS}\rangle
    \label{eqn:Gamma}
\end{equation} 
defined in the complex fermionic basis $\mathbf{C} = (c, c^{\dagger})^T$ as,
\begin{equation}
    \Gamma_f  = \frac{1}{2}\mathbb{I} - \frac{i}{4}W^{\dagger}\gamma W
    \label{eqn:Gammadef}
\end{equation}
where $W = \begin{pmatrix}
\mathbb{I}_L & \mathbb{I}_L \\
-i\mathbb{I}_L & i\mathbb{I}_L
\end{pmatrix}$ and it's easy to check from the Eqn.~\eqref{eqn:mrf} that 
\begin{equation}
    \mathbf{A} = W \mathbf{C}.
    \label{eqn:awc}
\end{equation}
We start with the quadratic form
\begin{equation}
U_L = \frac{1}{4} \sum_{i,j} A_i M_{ij} A_j ,
\end{equation}
where 
\begin{equation}
M \equiv P^{\mathrm T} \partial_\tau P
\end{equation} 
and $\mathbf A$ is the Majorana vector.
Define the covariance matrix of the reference state as
\begin{equation}
\gamma_{ij} \equiv \frac{i}{2} \langle [A_i, A_j] \rangle_{\rm ref} .
\end{equation}
We can write
\begin{equation}
A_i A_j = \frac{1}{2}[A_i, A_j] + \frac{1}{2}\{A_i, A_j\},
\end{equation}
and taking the expectation value in the reference state gives
\begin{eqnarray}
\langle A_i A_j \rangle_{\rm ref} &=& \frac{1}{2} \langle [A_i, A_j] \rangle_{\rm ref} + \frac{1}{2} \langle \{A_i, A_j\} \rangle_{\rm ref} \nonumber\\ 
&=& -i \gamma_{ij} + \frac{1}{2} \{A_i, A_j\}.
\end{eqnarray}

By the definition of normal ordering,
\begin{eqnarray}
:A_i A_j: &=& A_i A_j - \langle A_i A_j \rangle_{\rm ref} \nonumber\\
\quad &\Rightarrow& \quad A_i A_j = :A_i A_j: - i \gamma_{ij} + \frac{1}{2} \{A_i, A_j\}. \nonumber\\
\end{eqnarray}

Summing over indices with $M_{ij}$,
\begin{eqnarray}
\sum_{i,j} M_{ij} A_i A_j &=& \sum_{i,j} M_{ij} :A_i A_j: - i \sum_{i,j} M_{ij} \gamma_{ij} \nonumber\\
&& + \frac{1}{2} \sum_{i,j} M_{ij} \{A_i, A_j\} .
\end{eqnarray}

Using \(\{A_i, A_j\} = 2 \delta_{ij}\),
\begin{equation}
\frac{1}{2} \sum_{i,j} M_{ij} \{A_i, A_j\} = \sum_i M_{ii} = \mathrm{Tr}[M] .
\end{equation}

From the orthogonality of $P$, $P^{\mathrm T} P = \mathbb{I}$, we have
\begin{equation}
\partial_\tau (P^{\mathrm T} P) = (\partial_\tau P^{\mathrm T}) P + P^{\mathrm T} (\partial_\tau P) = 0 \quad \Rightarrow \quad M^{\mathrm T} = -M ,
\end{equation}
so $M$ is antisymmetric, and thus
\begin{equation}
\mathrm{Tr}[M] = 0 .
\end{equation}

Therefore
\begin{eqnarray}
\sum_{i,j} M_{ij} A_i A_j &=& \sum_{i,j} M_{ij} :A_i A_j: - i \sum_{i,j} M_{ij} \gamma_{ij} \nonumber\\
&=& \sum_{i,j} M_{ij} :A_i A_j: - i \, \mathrm{Tr}[ M \gamma ].
\end{eqnarray}

Including the prefactor \(1/4\) gives the final form of,
\begin{eqnarray}
U_L &=& \frac{1}{4} : \mathbf A^{\mathrm T} M \mathbf A : + i \frac{1}{4} \mathrm{Tr}[ M \gamma ]\nonumber\\
&=& \frac{1}{4}: \mathbf{A}^{\mathrm{T}} P^{\mathrm{T}} (\partial_\tau P) \mathbf{A} : +  i\frac{1}{4}\mathrm{Tr}[ P^{\mathrm{T}} (\partial_\tau P) \, \gamma ].\nonumber\\
\end{eqnarray}
Here, the first term is the operator part of the generator, while the second term is a c-number arising from the Gaussian correlations, reflecting the Wick contractions of the Majorana operators.
We now focus on the right hand side of the equation Eqn.~\eqref{eqn:proj_imag_flow} which we evaluate as,
\begin{widetext}
\begin{eqnarray}
    -\left(H - \langle H \rangle_\tau\right)\ket{\psi_{GS}} &=& -\left(H - \langle H \rangle_{GS}\right)U_{GS}\ket{ref}\nonumber \\
    &=& -U_{GS}U_{GS}^{\dagger}\left(H - \langle H \rangle_{GS}\right)U_{GS}\ket{ref} \nonumber \\
    &=& -U_{GS}\left[U_{GS}^{\dagger}HU_{GS} - \langle H \rangle_{GS}\right]\ket{ref} \nonumber \\
    &=& -U_{GS}\left[\langle H \rangle_{GS} + \frac{i}{4}:A^{\mathrm{T}}P^{\mathrm{T}}hPA: + \delta h - \langle H \rangle_{GS}\right]\ket{ref} \nonumber \\
    &=& -U_{GS}\left[\frac{i}{4}:A^{\mathrm{T}}P^{\mathrm{T}}hPA: + \delta h\right]\ket{ref} \nonumber \\
    &=& -U_{GS}U_R\ket{ref}
    \label{eqn:eomrhs}
\end{eqnarray}
\end{widetext}
where we have defined
\begin{eqnarray}
    U_R &=& \frac{i}{4}:A^{\mathrm{T}}P^{\mathrm{T}}hPA: + \delta h , \\
    h &=& 4\,\frac{\delta E}{\delta \gamma} ,
    \label{eqn:hdef}
\end{eqnarray}
with the covariance matrix given by \(\gamma = P \Omega P^{\mathrm{T}}\) as defined in Eqn.\eqref{eqn:gamma}. This expression originates from Gaussian expansion to first order.
Now equating the left and right hand side of Eqn.~\eqref{eqn:eomlhs} and Eqn.~\eqref{eqn:eomrhs}, we see that $U_{GS}$ drops off and we are simply left with 
\begin{eqnarray}
    U_L\ket{ref} &=& -U_R\ket{ref} \nonumber \\
    \frac{1}{4}
\mathbf{A}^{\mathrm{T}}\left[P^{\mathrm{T}} \partial_\tau P \right]\mathbf{A} \ket{ref} &=& -\frac{i}{4}:A^{\mathrm{T}}P^{\mathrm{T}}hPA:\ket{ref}\nonumber\\
\label{eqn:lhsrhs}
\end{eqnarray}
We define

\begin{equation}
M_L \equiv P^{\mathrm T}\partial_\tau P ,
\end{equation}
and consider the left hand side of Eqn.~\eqref{eqn:lhsrhs} in the multimode case,
\begin{widetext}
\begin{eqnarray}
:\mathbf A^{\mathrm T} M_L \mathbf A:\ket{ref}
&=&
:\begin{pmatrix}
\mathbf a^{\mathrm T} & \mathbf b^{\mathrm T}
\end{pmatrix}
\begin{pmatrix}
A_L & B_L \\
C_L & D_L
\end{pmatrix}
\begin{pmatrix}
\mathbf a \\
\mathbf b
\end{pmatrix}: \ket{ref}
\nonumber\\
&=&
:\mathbf a^{\mathrm T} A_L \mathbf a
+ \mathbf a^{\mathrm T} B_L \mathbf b
+ \mathbf b^{\mathrm T} C_L \mathbf a
+ \mathbf b^{\mathrm T} D_L \mathbf b:
\ket{ref}.
\end{eqnarray}
\end{widetext}
Here $A_L,B_L,C_L,D_L$ are $L\times L$ blocks and
\begin{equation}
\mathbf a = \widetilde{\mathbf C}^{\dagger} + \widetilde{\mathbf C},
\qquad
\mathbf b = i(\widetilde{\mathbf C}^{\dagger} - \widetilde{\mathbf C}),
\end{equation}
where
\begin{equation}
\widetilde{\mathbf C}^{\dagger} = (c_1^{\dagger},\dots,c_L^{\dagger}),
\qquad
\widetilde{\mathbf C} = (c_1,\dots,c_L)^{\mathrm T}.
\end{equation}

Substituting the Majorana operators in terms of fermionic operators,
\begin{widetext}
\begin{eqnarray}
:\mathbf A^{\mathrm T} M_L \mathbf A:\ket{ref}
&=&
:(\widetilde{\mathbf C}^{\dagger}+\widetilde{\mathbf C})^{\mathrm T}
A_L
(\widetilde{\mathbf C}^{\dagger}+\widetilde{\mathbf C})
\nonumber\\
&+&
(\widetilde{\mathbf C}^{\dagger}+\widetilde{\mathbf C})^{\mathrm T}
B_L
i(\widetilde{\mathbf C}^{\dagger}-\widetilde{\mathbf C})
\nonumber\\
&+&
i(\widetilde{\mathbf C}^{\dagger}-\widetilde{\mathbf C})^{\mathrm T}
C_L
(\widetilde{\mathbf C}^{\dagger}+\widetilde{\mathbf C})
\nonumber\\
&+&
i(\widetilde{\mathbf C}^{\dagger}-\widetilde{\mathbf C})^{\mathrm T}
D_L
i(\widetilde{\mathbf C}^{\dagger}-\widetilde{\mathbf C}):
\ket{ref}.
\end{eqnarray}
\end{widetext}

Using normal ordering together with
\begin{equation}
c_j \ket{ref} = 0 \qquad \forall j ,
\end{equation}
all terms containing at least one annihilation operator vanish when acting on the reference vacuum. Therefore only the purely creation operator sector survives, yielding
\begin{widetext}
\begin{eqnarray}
:\mathbf A^{\mathrm T} M_L \mathbf A:\ket{ref}
&=&
:\widetilde{\mathbf C}^{\dagger\,\mathrm T}
A_L
\widetilde{\mathbf C}^{\dagger}
+ i\widetilde{\mathbf C}^{\dagger\,\mathrm T}
B_L
\widetilde{\mathbf C}^{\dagger}
\nonumber\\
&+&
i\widetilde{\mathbf C}^{\dagger\,\mathrm T}
C_L
\widetilde{\mathbf C}^{\dagger}
- \widetilde{\mathbf C}^{\dagger\,\mathrm T}
D_L
\widetilde{\mathbf C}^{\dagger}:
\ket{ref}
\nonumber\\
&=&
:\begin{pmatrix}
\widetilde{\mathbf C}^{\dagger\,\mathrm T} &
i\widetilde{\mathbf C}^{\dagger\,\mathrm T}
\end{pmatrix}
M_L
\begin{pmatrix}
\widetilde{\mathbf C}^{\dagger} \\
i\widetilde{\mathbf C}^{\dagger}
\end{pmatrix}:
\ket{ref}.
\label{eqn:lhssimp}
\end{eqnarray}
\end{widetext}
It is important to emphasise that the same line of reasoning applies not only to the even–parity vacuum, but equally to an odd–parity reference state. In the latter case one additionally encounters terms that are linear in the fermionic operators acting on the reference state; however, these do not impose any further constraints and are automatically satisfied. The essential contribution arises from the quadratic action of operators on the reference state, which is the only part relevant for the structure of the problem.
Similarly, we now take the multimode case to cast the right-hand side of Eqn.~\eqref{eqn:lhsrhs} into a form suitable for comparison. We define
\begin{equation}
M_R \equiv P^{\mathrm{T}} h P ,
\end{equation}
and evaluate
\begin{widetext}
\begin{eqnarray}
-i:\mathbf A^{\mathrm T} M_R \mathbf A:\ket{ref}
&=& -i
:\begin{pmatrix}
\mathbf a^{\mathrm T} & \mathbf b^{\mathrm T}
\end{pmatrix}
\begin{pmatrix}
A_R & B_R \\
C_R & D_R
\end{pmatrix}
\begin{pmatrix}
\mathbf a \\
\mathbf b
\end{pmatrix}: \ket{ref}
\nonumber\\
&=& -i:
\mathbf a^{\mathrm T} A_R \mathbf a
+ \mathbf a^{\mathrm T} B_R \mathbf b
+ \mathbf b^{\mathrm T} C_R \mathbf a
+ \mathbf b^{\mathrm T} D_R \mathbf b:
\ket{ref}.
\end{eqnarray}
Substituting the Majorana operators in terms of fermionic operators
\begin{equation}
\mathbf a = \widetilde{\mathbf C}^{\dagger} + \widetilde{\mathbf C},
\qquad
\mathbf b = i(\widetilde{\mathbf C}^{\dagger} - \widetilde{\mathbf C}),
\end{equation}
and using
\begin{equation}
\widetilde{\mathbf C}^{\dagger} = (c_1^{\dagger},\dots,c_L^{\dagger}),
\qquad
\widetilde{\mathbf C} = (c_1,\dots,c_L)^{\mathrm T},
\end{equation}
we have
\begin{eqnarray}
-i:\mathbf A^{\mathrm T} M_R \mathbf A:\ket{ref}
&=&
-i:(\widetilde{\mathbf C}^{\dagger} + \widetilde{\mathbf C})^{\mathrm T} A_R (\widetilde{\mathbf C}^{\dagger} + \widetilde{\mathbf C}) \nonumber\\
&+& (\widetilde{\mathbf C}^{\dagger} + \widetilde{\mathbf C})^{\mathrm T} B_R i(\widetilde{\mathbf C}^{\dagger} - \widetilde{\mathbf C}) \nonumber\\
&+& i(\widetilde{\mathbf C}^{\dagger} - \widetilde{\mathbf C})^{\mathrm T} C_R (\widetilde{\mathbf C}^{\dagger} + \widetilde{\mathbf C}) \nonumber\\
&+& i(\widetilde{\mathbf C}^{\dagger} - \widetilde{\mathbf C})^{\mathrm T} D_R i(\widetilde{\mathbf C}^{\dagger} - \widetilde{\mathbf C}):
\ket{ref}.
\end{eqnarray}
Using normal ordering and the fact that
\begin{equation}
c_j \ket{ref} = 0 \qquad \forall j,
\end{equation}
only terms containing two creation operators survive, giving
\begin{eqnarray}
-i:\mathbf A^{\mathrm T} M_R \mathbf A:\ket{ref}
&=&
:\widetilde{\mathbf C}^{\dagger\,\mathrm T} (B_R + C_R) \widetilde{\mathbf C}^{\dagger} + \widetilde{\mathbf C}^{\dagger\,\mathrm T} (D_R - A_R) (i \widetilde{\mathbf C}^{\dagger}):
\ket{ref} \nonumber\\
&=&
\frac{1}{2}:
\begin{pmatrix}
\widetilde{\mathbf C}^{\dagger\,\mathrm T} & i \widetilde{\mathbf C}^{\dagger\,\mathrm T}
\end{pmatrix}
\begin{pmatrix}
B_R + C_R & D_R - A_R \\
D_R - A_R & -(B_R + C_R)
\end{pmatrix}
\begin{pmatrix}
\widetilde{\mathbf C}^{\dagger} \\
i \widetilde{\mathbf C}^{\dagger}
\end{pmatrix}:
\ket{ref} \nonumber\\
&=&
\frac{1}{2}:
\begin{pmatrix}
\widetilde{\mathbf C}^{\dagger\,\mathrm T} & i \widetilde{\mathbf C}^{\dagger\,\mathrm T}
\end{pmatrix}
(M_R \Omega - \Omega M_R)
\begin{pmatrix}
\widetilde{\mathbf C}^{\dagger} \\
i \widetilde{\mathbf C}^{\dagger}
\end{pmatrix}:
\ket{ref} \nonumber\\
&=&
\frac{1}{2}:
\begin{pmatrix}
\widetilde{\mathbf C}^{\dagger\,\mathrm T} & i \widetilde{\mathbf C}^{\dagger\,\mathrm T}
\end{pmatrix}
(P^{\mathrm{T}} h P \Omega - \Omega P^{\mathrm{T}} h P)
\begin{pmatrix}
\widetilde{\mathbf C}^{\dagger} \\
i \widetilde{\mathbf C}^{\dagger}
\end{pmatrix}:
\ket{ref}.
\label{eqn:rhssimp}
\end{eqnarray}
\end{widetext}
 It is important to note again, that the same line of reasoning applies not only to the even–parity vacuum, but
equally to an odd–parity reference state. Now equating LHS and RHS of Eqn.~\eqref{eqn:lhssimp} and Eqn.~\eqref{eqn:rhssimp} and using $P^{\mathrm{T}}P = \mathbb{I}$ we get,
\begin{eqnarray}
    P^{\mathrm{T}} \partial_\tau P &=& \frac{1}{2} \left(P^{\mathrm{T}} h P\Omega - P^{\mathrm{T}}P\Omega P^{\mathrm{T}} h P \right) \nonumber \\
    \partial_\tau P &=& \frac{1}{2} \left[ h P\Omega - \left(P\Omega P^{\mathrm{T}}\right) h P \right] \nonumber \\
    \partial_\tau P &=& \frac{1}{2} \left( h P\Omega - \gamma h P \right)
    \label{eqn:mainP}
\end{eqnarray}
The goal is of course to find the flow equation for the covariant matrix $\gamma$. So we use $\gamma = P \Omega P^{\mathrm{T}}$ to derive,
\begin{equation}
    \partial_\tau\gamma = (\partial_\tau P) \Omega P^{\mathrm{T}} + P \Omega (\partial_\tau P^{\mathrm{T}})
    \label{eqn:partialgamma}
\end{equation}
Using orthogonality property $PP^{\mathrm{T}} = \mathbb{I}$, we get, $P(\partial_\tau P^{\mathrm{T}}) + (\partial_\tau P)P^{\mathrm{T}} = 0$, which further gives $\partial_\tau P^{\mathrm{T}} = - P^{\mathrm{T}} (\partial_\tau P) P^{\mathrm{T}}$. We substitute this and the relation in Eqn.~\eqref{eqn:mainP} to evaluate flow equation of gamma in Eqn.~\eqref{eqn:partialgamma}, which simplifies to,
\begin{eqnarray}
    \partial_\tau\gamma &=& (\partial_\tau P) \Omega P^{\mathrm{T}} + P \Omega (\partial_\tau P^{\mathrm{T}}) \nonumber\\
     &=&  \frac{1}{2} \left( h P\Omega - \gamma h P \right)\Omega P^{\mathrm{T}} + P \Omega\left[- P^{\mathrm{T}} (\partial_\tau P) P^{\mathrm{T}}\right] \nonumber \\
     &=&  \frac{1}{2} \left( h P\Omega - \gamma h P \right)\Omega P^{\mathrm{T}}\nonumber\\ 
     && + P \Omega\left[- P^{\mathrm{T}} (\frac{1}{2} \left( h P\Omega - \gamma h P \right)) P^{\mathrm{T}}\right] \nonumber \\
     &=& -h -\gamma h \gamma
     \label{eqn:gammaflow}
\end{eqnarray} where we have used $\gamma = P \Omega P^{\mathrm{T}}$, $PP^{\mathrm{T}} = \mathbb{I}$,  $\Omega^2 = -\mathbb{I}$ and $\gamma^2 = -\mathbb{I}$. Using the relation of $\Gamma = \Gamma_f$ to $\gamma$ in Eqn.~\eqref{eqn:Gammadef}, the inverse relation $W^\dagger \gamma W = 4i\left(\Gamma - \frac{1}{2}\mathbb{I}\right)$, Eqn.~\eqref{eqn:gammaflow} and $WW^\dagger = 2\mathbb{I}$, one can derive the flow equation for the fermionic covariance matrix $\Gamma$,
\begin{widetext}
\begin{eqnarray}
    \partial_\tau \Gamma &=& -\frac{i}{4}W^\dagger \partial_\tau \gamma W \nonumber \\
    &=& -\frac{i}{4}W^\dagger (-h - \gamma h \gamma) W \nonumber \\
    &=& \frac{i}{4}W^\dagger (h + \gamma h \gamma) W \nonumber \\
    &=& \frac{i}{4} (W^\dagger h W + W^\dagger\gamma h \gamma W)  \nonumber \\
    &=& \frac{i}{4} (W^\dagger h W + W^\dagger\gamma \frac{WW^\dagger}{2} h \frac{WW^\dagger}{2} \gamma W)  \nonumber \\
    &=& \frac{i}{4} (W^\dagger h W + \frac{1}{4}[W^\dagger\gamma W] [W^\dagger h W][W^\dagger \gamma W])  \nonumber \\
    &=& \frac{i}{4} \left(W^\dagger h W + \frac{1}{4}\left[4i\left(\Gamma - \frac{1}{2}\mathbb{I}\right)\right] \left[W^\dagger h W\right]\left[4i\left(\Gamma - \frac{1}{2}\mathbb{I}\right)\right]\right)  \nonumber \\
    &=& \frac{i}{4} \left(W^\dagger h W -4\left[\left(\Gamma - \frac{1}{2}\mathbb{I}\right)\right] \left[W^\dagger h W\right]\left[\left(\Gamma - \frac{1}{2}\mathbb{I}\right)\right]\right)  \nonumber \\
    &=& \frac{i}{4} \left(W^\dagger h W -4\left[\left(\Gamma - \frac{1}{2}\mathbb{I}\right)\right] \left[\left(W^\dagger h W\Gamma - \frac{W^\dagger h W}{2}\right)\right]\right)  \nonumber \\
    &=& \frac{i}{4} \left(W^\dagger h W -4\left[\Gamma W^\dagger h W\Gamma - \Gamma\frac{W^\dagger h W}{2} - \frac{W^\dagger h W\Gamma}{2} + \frac{W^\dagger h W}{4}\right]\right)  \nonumber \\
    &=& \frac{i}{4} \left[W^\dagger h W -4\Gamma W^\dagger h W\Gamma + 4\Gamma\frac{W^\dagger h W}{2} + 4\frac{W^\dagger h W\Gamma}{2} - W^\dagger h W\right]  \nonumber \\
    &=& i \left[ -\Gamma W^\dagger h W\Gamma + \frac{\Gamma W^\dagger h W}{2} + \frac{W^\dagger h W\Gamma}{2}\right]  \nonumber \\
    &=&  \left[ -2\Gamma \left(\frac{i}{2}W^\dagger h W\right)\Gamma + \Gamma \left(\frac{i}{2}W^\dagger h W\right) + \left(\frac{i}{2}W^\dagger h W\right)\Gamma\right]  \nonumber \\
    &=&  \left[ -2\Gamma \tilde{h}\Gamma + \Gamma \tilde{h} + \tilde{h}\Gamma\right]
    \label{eqn:Gammaflow}
\end{eqnarray}
\end{widetext}
where $\tilde{h} \equiv \frac{i}{2}W^\dagger h W$ has been used in the last line. We use the relation $\gamma^T = P\Omega^{\mathrm{T}} P^{\mathrm{T}} = -P\Omega P^{\mathrm{T}} = -\gamma$ [$\Omega^{\mathrm{T}} = -\Omega$ can be easily seen in Eqn.~\eqref{eqn:Omega}] and 
\begin{equation}
    \Gamma^{\mathrm{T}} = \frac{1}{2}\mathbb{I} - \frac{i}{4} W^{\mathrm{T}}\gamma^{\mathrm{T}}(W^\dagger)^{\mathrm{T}} = \frac{1}{2}\mathbb{I} + \frac{i}{4} W^{\mathrm{T}}\gamma W^* 
\end{equation}
where $*$ means complex conjugation, to cast $\tilde{h}$ into a more favorable form. For this we need to know the relations,
\begin{eqnarray}
    \frac{\partial\Gamma^{\mathrm{T}}_{ij}}{\partial \gamma_{kl}} &=& \frac{i}{4} \frac{\partial}{\partial \gamma_{kl}} \sum_{n,s} W^{\mathrm{T}}_{i,n}\gamma_{n,s}W^*_{s,j} \nonumber \\
    &=& \frac{i}{4} \sum_{n,s} W^{\mathrm{T}}_{i,n}\delta_{n,k}\delta_{s,l}W^*_{s,j} \nonumber \\
    &=& \frac{i}{4} \sum_{n,s} W^{\mathrm{T}}_{i,k}W^*_{l,j}
    \label{eqn:Gammabygamma}
\end{eqnarray}
and,

\begin{eqnarray}
    \frac{\partial E}{\partial \gamma_{kl}} &=& \sum_{i,j} \frac{\partial E}{\partial \Gamma^{\mathrm{T}}_{ij}}\frac{\partial \Gamma^{\mathrm{T}}_{ij}}{\partial \gamma_{kl}} \nonumber\\
    &=& \frac{i}{4}\sum_{i,j} \frac{\partial E}{\partial \Gamma^{\mathrm{T}}_{ij}}W^{\mathrm{T}}_{i,k}W^*_{l,j} \nonumber\\
    &=& \frac{i}{4}\sum_{i,j} W_{k,i}\frac{\partial E}{\partial \Gamma^{\mathrm{T}}_{ij}}(W^*)^{\mathrm{T}}_{j,l} \nonumber\\
    &=& \frac{i}{4}\sum_{i,j} W_{k,i}\frac{\partial E}{\partial \Gamma^{\mathrm{T}}_{ij}}W^\dagger_{j,l} \\
    \frac{\partial E}{\partial \gamma} &=& \frac{i}{4}W\frac{\partial E}{\partial \Gamma^{\mathrm{T}}}W^\dagger
    \label{eqn:delEbyGammaT}
\end{eqnarray}

where we used previous relation Eqn.~\eqref{eqn:Gammabygamma}. Now we evaluate,

\begin{eqnarray}
    \tilde{h} &=& \frac{i}{2}W^\dagger h W \nonumber \\
    &=& \frac{i}{2}W^\dagger \left(4 \frac{\partial E}{\partial \gamma}\right) W \nonumber \\
    &=& \frac{i}{2}W^\dagger \left(4 \frac{i}{4}W\frac{\partial E}{\partial \Gamma^{\mathrm{T}}}W^\dagger\right) W \nonumber \\
    &=& -\frac{1}{2}(W^\dagger W)\frac{\partial E}{\partial \Gamma^{\mathrm{T}}}(W^\dagger W) \nonumber \\
    &=& -\frac{1}{2}(2\mathbb{I})\frac{\partial E}{\partial \Gamma^{\mathrm{T}}}(2\mathbb{I}) \nonumber \\
    &=& -2\frac{\partial E}{\partial \Gamma^{\mathrm{T}}}
    \label{eqn:htilde}
\end{eqnarray}
where we used $h$ as defined in Eqn.~\eqref{eqn:hdef}, the relation in previous Eqn.~\eqref{eqn:delEbyGammaT} and $W^\dagger W = 2\mathbb{I}$ and $E$ as defined in Eqn.~\eqref{eqn:Edef}.

\subsection{Transformations and Matrix Elements for the Flow Equations}
\label{sec:sm_transformations}

To evaluate the $\tilde{h}$ in Eqn.~\eqref{eqn:htilde}, we first need to know how the fermionic operators, $C = [c_1,...,c_L,c^\dagger_1,...,c^\dagger_L]^T$ transforms under the action of the Gaussian unitary defined in Eqn.~\eqref{eqn:gsum}.

\begin{eqnarray}
    U_{GS} &=&  \exp\!\left( \frac{i}{4} \, \mathbf{A}^\mathrm{T} \, \xi \, \mathbf{A} \right) \nonumber = \exp\!\left( \frac{i}{4} \, (\mathbf{C}W)^\mathrm{T} \, \xi \, (W\mathbf{C}) \right) \nonumber\\
    &=&  \exp\!\left( \frac{i}{4} \, \mathbf{C}^\mathrm{T}W^\mathrm{T} \, \xi \, W\mathbf{C} \right) \nonumber =  \exp\!\left( \frac{i}{4} \, \mathbf{C}^\mathrm{T}(\Sigma\Sigma)W^\mathrm{T} \, \xi \, W\mathbf{C} \right) \nonumber \\
    &=&  \exp\!\left( \frac{i}{4} \, (\mathbf{C}^\mathrm{T}\Sigma)(\Sigma W^\mathrm{T}) \, \xi \, W\mathbf{C} \right) \nonumber =  \exp\!\left( \frac{i}{4} \, \mathbf{C}^\dagger W^\dagger \, \xi \, W \mathbf{C} \right) \nonumber \\
    &=&  \exp\!\left( \frac{i}{2} \, \mathbf{C}^\dagger \left(\frac{1}{2}W^\dagger \, \xi \, W\right)\mathbf{C} \right) \nonumber =  \exp\!\left( \frac{i}{2} \, \mathbf{C}^\dagger \xi_f \mathbf{C} \right) = U_{GS}^f \nonumber \\
    \label{eqn:gsuf}
\end{eqnarray}
where we have used the relation $\mathbf{A} = W \mathbf{C}$ in Eqn.~\eqref{eqn:awc}, $\Sigma = \begin{pmatrix}
0 & \mathbb{I}_L \\
\mathbb{I}_L & 0
\end{pmatrix}$, $\Sigma^2 = \mathbb{I}$, $W^\dagger = \Sigma W^{\mathrm{T}}$, $\mathbf{C}^\dagger = \mathbf{C}^{\mathrm{T}}\Sigma$ and defined $\xi_f \equiv \frac{1}{2}W^\dagger \, \xi \, W$, which are straight forward to verify.

Next we show action of $U_{GS}^f$ on fermionic vector $\mathbf{C}$ using Eqn.~\eqref{eqn:udau},
\begin{widetext}
\begin{eqnarray}
    U^\dagger_{GS} \mathbf{A} U_{GS} &=& P\mathbf{A} \nonumber \\
    U^\dagger_{GS} W\mathbf{C} U_{GS} &=& PW\mathbf{C} \nonumber \\
    U^\dagger_{GS} \left(\sum_\beta W_{\alpha,\beta}\mathbf{C}_\beta\right) U_{GS} &=& \sum_{\beta, \nu}P_{\alpha,\beta}W_{\beta,\nu}\mathbf{C}_\nu \nonumber \\
    \sum_\beta W_{\alpha,\beta}\left(U^\dagger_{GS}\mathbf{C}_\beta U_{GS}\right)  &=& \sum_{\beta,\nu}P_{\alpha,\beta}W_{\beta,\nu}\mathbf{C}_\nu \nonumber \\
    \sum_{\alpha,\beta} W^{-1}_{\gamma,\alpha}W_{\alpha,\beta}\left(U^\dagger_{GS}\mathbf{C}_\beta U_{GS}\right)  &=& \sum_{\alpha,\beta, \nu}W^{-1}_{\gamma,\alpha}P_{\alpha,\beta}W_{\beta,\nu}\mathbf{C}_\nu \nonumber \\
    \sum_{\alpha,\beta} \delta_{\gamma,\beta}\left(U^\dagger_{GS}\mathbf{C}_\beta U_{GS}\right)  &=& \sum_{\alpha,\beta, \nu}W^{-1}_{\gamma,\alpha}P_{\alpha,\beta}W_{\beta,\nu}\mathbf{C}_\nu \nonumber \\
    U^\dagger_{GS}\mathbf{C}_\gamma U_{GS}  &=& \sum_{\nu}\left(\sum_{\alpha,\beta}W^{-1}_{\gamma,\alpha}P_{\alpha,\beta}W_{\beta,\nu}\right)\mathbf{C}_\nu \nonumber \\
    U^\dagger_{GS}\mathbf{C}_\gamma U_{GS}  &=& \left(P^f \mathbf{C}\right)_\gamma \nonumber \\
    U^\dagger_{GS}\mathbf{C} U_{GS}  &=& P^f \mathbf{C} \nonumber \\
\end{eqnarray}
\end{widetext}
We use $WW^\dagger = 2\mathbb{I} \to W^{-1} = \frac{1}{2}W^\dagger$ and $\xi_f \equiv \frac{1}{2}W^\dagger \, \xi \, W$ to simplify 
\begin{eqnarray}
    P^f &=& W^{-1} P W = exp(-iW^{-1}\xi W) \nonumber \\ 
    &=& exp\left(-i\frac{1}{2}W^\dagger \xi W\right) = exp(-i\xi_f)
    \label{eqn:udcu}
\end{eqnarray}

{Using the relation operator rotation above, the decomposition of higher order correlators via Wick's theorem can be derived.}
Focusing, on the problem Hamiltonian, we can see what $\tilde{h}$ in Eqn.~\eqref{eqn:htilde} is, by first estimating $E_p = \langle\psi_{GS}\vert H \vert \psi_{GS}\rangle$ of the problem Hamiltonian $H(\vec{x})$ in Eqn.~\eqref{eq:energy_fermionization} with respect to the fermionic Gaussian ansatz,
\begin{equation}
        H(\vec{x}) = \sum_{ij} \Big( V_{ij} n_i n_j + \sum_j\bar{\mu}_jn_j + E_1(\vec{x}) + E_0\Big),
\end{equation}
We use Wick's theorem result,
\begin{eqnarray}
    \langle n_i n_j \rangle &=& \langle c^\dagger_i c_i c^\dagger_j c_j \rangle \nonumber \\
    &=& \langle c^\dagger_i c_i \rangle\langle c^\dagger_j c_j \rangle - \langle c^\dagger_i c^\dagger_j \rangle \langle c_i c_j \rangle + \langle c^\dagger_i c_j \rangle \langle c_i c^\dagger_j \rangle \nonumber \\
\end{eqnarray}
to find (ignoring irrelevant constants removed by derivative),
\begin{widetext}
\begin{eqnarray}
E_p &=& \sum_{i,j} V_{i,j} \left\{\langle n_i \rangle\langle n_j \rangle 
- \langle c^\dagger_i c^\dagger_j \rangle \langle c_i c_j \rangle 
+ \langle c^\dagger_i c_j \rangle \langle c_i c^\dagger_j \rangle 
\right\} 
+ \sum_i \mu_i \langle n_i \rangle \nonumber \\
&=& \frac{1}{2}\sum_{i,j} V_{i,j} \left\{
\langle n_i \rangle\langle n_j \rangle 
+ \langle n_i \rangle\langle n_j \rangle 
- \langle c^\dagger_i c^\dagger_j \rangle \langle c_i c_j \rangle 
- \langle c^\dagger_i c^\dagger_j \rangle \langle c_i c_j \rangle 
+ \langle c^\dagger_i c_j \rangle \langle c_i c^\dagger_j \rangle 
+ \langle c^\dagger_i c_j \rangle \langle c_i c^\dagger_j \rangle 
\right\} 
+ \sum_i \frac{\mu_i}{2} \langle n_i \rangle + \sum_i \frac{\mu_i}{2} \langle n_i \rangle \nonumber \\
&=& \frac{1}{2}\sum_{i,j} V_{i,j} \left\{
\langle c^\dagger_i c_i \rangle\langle c^\dagger_j c_j \rangle 
+ \langle (1-c_ic^\dagger_i) \rangle\langle (1-c_jc^\dagger_j) \rangle 
- \langle c^\dagger_i c^\dagger_j \rangle \langle c_i c_j \rangle 
- \langle -c^\dagger_j c^\dagger_i \rangle \langle -c_j c_i \rangle 
+ \langle c^\dagger_i c_j \rangle \langle c_i c^\dagger_j \rangle 
+ \langle -c_jc^\dagger_i \rangle \langle -c^\dagger_j c_i \rangle 
\right\} \nonumber\\
&& + \sum_i \frac{\mu_i}{2} \langle c^\dagger_ic_i \rangle + \sum_i \frac{\mu_i}{2} \langle 1-c_ic^\dagger_i \rangle \nonumber \\
&=& \frac{1}{2}\sum_{i,j} V_{i,j} \left\{
\langle c^\dagger_i c_i \rangle\langle c^\dagger_j c_j \rangle 
+ \langle c_ic^\dagger_i \rangle\langle c_jc^\dagger_j \rangle 
- \langle c^\dagger_i c^\dagger_j \rangle \langle c_i c_j \rangle 
- \langle c^\dagger_j c^\dagger_i \rangle \langle c_j c_i \rangle 
+ \langle c^\dagger_i c_j \rangle \langle c_i c^\dagger_j \rangle 
+ \langle c_jc^\dagger_i \rangle \langle c^\dagger_j c_i \rangle 
\right\} \nonumber\\
&& + \sum_i \frac{\mu_i}{2} \langle c^\dagger_ic_i \rangle - \sum_i \frac{\mu_i}{2} \langle c_ic^\dagger_i \rangle +\sum_i \frac{\mu_i}{2} - \frac{1}{2}\sum_{i,j} V_{i,j} \langle c_i c^\dagger_i\rangle - \frac{1}{2}\sum_{i,j} V_{i,j} \langle c_j c^\dagger_j\rangle + \frac{1}{2}\sum_{i,j} V_{i,j} \nonumber  \\
&=& \frac{1}{2}\sum_{i,j} V_{i,j} \left\{
\langle c^\dagger_i c_i \rangle\langle c^\dagger_j c_j \rangle 
+ \langle c_ic^\dagger_i \rangle\langle c_jc^\dagger_j \rangle 
- \langle c^\dagger_i c^\dagger_j \rangle \langle c_i c_j \rangle 
- \langle c^\dagger_j c^\dagger_i \rangle \langle c_j c_i \rangle 
+ \langle c^\dagger_i c_j \rangle \langle c_i c^\dagger_j \rangle 
+ \langle c_jc^\dagger_i \rangle \langle c^\dagger_j c_i \rangle 
\right\} \nonumber\\
&& + \sum_i \frac{\mu_i}{2} \langle c^\dagger_ic_i \rangle - \sum_i \frac{\mu_i}{2} \langle c_ic^\dagger_i \rangle +\sum_i \frac{\mu_i}{2} - \sum_{i,j} V_{i,j} \langle c_j c^\dagger_j\rangle + \frac{1}{2}\sum_{i,j} V_{i,j} \nonumber  \\
\label{eqn:Ep}
\end{eqnarray}
\end{widetext}
where in the last line we used $V_{i,j} = V_{j,i}$ to combine the second and third last terms. Let us write the $\Gamma = \langle \psi_{GS} \vert CC^{\dagger}\vert \psi_{GS}\rangle$ defined in Eqn.~\eqref{eqn:Gamma}, in components as
\begin{equation}
\Gamma_{ab} = \langle C_a C_b^\dagger \rangle .
\end{equation}

For example for $2-$modes,
\begin{equation}
\mathbf C^\dagger =
\begin{pmatrix}
c_1^\dagger & c_2^\dagger & c_1 & c_2
\end{pmatrix},
\end{equation}
the full $4\times4$ matrix reads
\begin{equation}
\renewcommand{\arraystretch}{1.7}
\Gamma =
\begin{pmatrix}
\langle c_1 c_1^\dagger \rangle &
\langle c_1 c_2^\dagger \rangle &
\langle c_1 c_1 \rangle &
\langle c_1 c_2 \rangle
\\
\langle c_2 c_1^\dagger \rangle &
\langle c_2 c_2^\dagger \rangle &
\langle c_2 c_1 \rangle &
\langle c_2 c_2 \rangle
\\
\langle c_1^\dagger c_1^\dagger \rangle &
\langle c_1^\dagger c_2^\dagger \rangle &
\langle c_1^\dagger c_1 \rangle &
\langle c_1^\dagger c_2 \rangle
\\
\langle c_2^\dagger c_1^\dagger \rangle &
\langle c_2^\dagger c_2^\dagger \rangle &
\langle c_2^\dagger c_1 \rangle &
\langle c_2^\dagger c_2 \rangle
\end{pmatrix}
\end{equation}
\renewcommand{\arraystretch}{1}

Its transpose is therefore
\begin{equation}
\renewcommand{\arraystretch}{1.7}
\Gamma^{\mathrm T} =
\begin{pmatrix}
\langle c_1 c_1^\dagger \rangle &
\langle c_2 c_1^\dagger \rangle &
\langle c_1^\dagger c_1^\dagger \rangle &
\langle c_2^\dagger c_1^\dagger \rangle
\\
\langle c_1 c_2^\dagger \rangle &
\langle c_2 c_2^\dagger \rangle &
\langle c_1^\dagger c_2^\dagger \rangle &
\langle c_2^\dagger c_2^\dagger \rangle
\\
\langle c_1 c_1 \rangle &
\langle c_2 c_1 \rangle &
\langle c_1^\dagger c_1 \rangle &
\langle c_2^\dagger c_1 \rangle
\\
\langle c_1 c_2 \rangle &
\langle c_2 c_2 \rangle &
\langle c_1^\dagger c_2 \rangle &
\langle c_2^\dagger c_2 \rangle
\end{pmatrix}.
\end{equation}
\renewcommand{\arraystretch}{1}

More transparently, in $2\times2$ block form,
\begin{equation}
\Gamma =
\begin{pmatrix}
\langle c_i c_j^\dagger \rangle & \langle c_i c_j \rangle \\
\langle c_i^\dagger c_j^\dagger \rangle & \langle c_i^\dagger c_j \rangle
\end{pmatrix},
\end{equation}
and its transpose,
\begin{equation}
\Gamma^{\mathrm T} =
\begin{pmatrix}
\langle c_i c_j^\dagger \rangle & \langle c_i^\dagger c_j^\dagger \rangle \\
 \langle c_i c_j \rangle & \langle c_i^\dagger c_j \rangle
\end{pmatrix},
\end{equation}
One must be careful about $(i,j)$ index orderings within each sub-block as well during transposition.
We want to evaluate $\tilde{h}_p = -2 \frac{\partial E_p}{\partial(\Gamma^{\mathrm{T}})_{m,n}}$, for which we have to evaluate three independent terms as the rest of the terms will be related via symmetry. We first evaluate the diagonal term,
\begin{widetext}
    \begin{eqnarray}
    -2 \frac{\partial E_p}{\partial(\Gamma^{\mathrm{T}})_{m,m}} &=& -2 \frac{\partial E_p}{\partial\langle c_m c^\dagger_m\rangle} \nonumber\\
    &=& -2\times\frac{1}{2}\sum_{i,j} V_{i,j}\left[\delta_{m,i} \langle c_j c^\dagger_j\rangle + \langle c_i c^\dagger_i\rangle \delta_{m,j}\right] -2\times(-1)\sum_{i,j} V_{i,j}\delta_{m,j} - 2\times\left(-\frac{1}{2}\right) \sum_i \mu_i \delta_{m,i} \nonumber \\
    &=& -\sum_{j} V_{m,j}\langle c_j c^\dagger_j\rangle  -\sum_{i} V_{i,m}\langle c_i c^\dagger_i\rangle + 2\sum_{i} V_{i,m} + \mu_m \nonumber \\
    &=&  -2\sum_{i} V_{m,i}\langle c_i c^\dagger_i\rangle + 2\sum_{i} V_{i,m} + \mu_m \nonumber \\
    &=&  2\sum_{i} V_{m,i}\langle c^\dagger_i c_i \rangle + \mu_m \nonumber \\
    &=&  2\sum_{i} V_{m,i}\Gamma_{i+L,i+L} + \mu_m \nonumber \\
    \label{eqn:nndiag}
\end{eqnarray}
\end{widetext}
where we used $V_{i,m} = V_{m,i}$. We next evaluate the off-diagonal hopping term,
\begin{widetext}
    \begin{eqnarray}
    -2 \frac{\partial E_p}{\partial\langle c_n c^\dagger_m\rangle}
    &=& -2\times\frac{1}{2}\sum_{i,j} V_{i,j}\left[\langle c^\dagger_i c_j \rangle \delta_{n,i}\delta_{m,j}   + \delta_{n,j} \delta_{m,i} \langle c^\dagger_j c_i\rangle\right] = - V_{n,m}\langle c^\dagger_n c_m \rangle  - V_{m,n} \langle c^\dagger_n c_m\rangle \nonumber \\
    &=& - 2V_{n,m}\langle c^\dagger_n c_m \rangle = - 2V_{n,m} \Gamma_{n+L,m+L}
    \label{eqn:nnhop}
\end{eqnarray}
\end{widetext}
We finally evaluate the (off-diagonal) pairing term,
\begin{widetext}
    \begin{eqnarray}
    -2 \frac{\partial E_p}{\partial\langle c^\dagger_n c^\dagger_m\rangle}
    &=& -2\times\left(-\frac{1}{2}\right)\sum_{i,j} V_{i,j}\left[\delta_{j,n}\delta_{i,m} \langle c_j c_i \rangle   + \delta_{j,n}\delta_{i,m} \langle c_j c_i \rangle \right] = V_{n,m}\langle c_n c_m \rangle  + V_{n,m} \langle c_n c_m\rangle \nonumber \\
    &=& 2V_{m,n}\langle c_n c_m \rangle = - 2V_{m,n}\langle c_m c_n \rangle = -2 V_{m,n}\Gamma_{m,n+L}
    \label{eqn:nnpair}
\end{eqnarray}
\end{widetext}
Therefore, for the problem Hamiltonian $\tilde{h} = \tilde{h}_p$ in matrix form is BdG like,
\begin{equation}
\tilde{h}_p =
\begin{pmatrix}
\varepsilon^p (\tau) & \Delta^p (\tau) \\
\Delta^p (\tau)^\dagger & -\varepsilon^p(\tau)^{\mathrm{T}}
\end{pmatrix},
\end{equation}
where,
\begin{eqnarray}
    \varepsilon^p_{m,n} (\tau) &=& \delta_{m,n}\left[ \mu_m +2 \sum_n V_{m,n} \Gamma_{n+L,n+L}(\tau)\right] - 2V_{m,n}\Gamma_{n+L,m+L}(\tau) \nonumber \\
    \Delta^p_{m,n} (\tau) &=& -2 V_{m,n} \Gamma_{m,n+L} (\tau)
    \label{eqn:nnhtildemat}
\end{eqnarray}

We can do a similar derivation of $\tilde{h} = \tilde{h}_m$ for the BdG mixer Hamiltonian defined in Eqn.~\eqref{eqn:hammix} by first finding $E_m = \langle \psi_{GS}\vert H_{\mathrm{BdG}} \vert \psi_{GS} \rangle$,
\begin{widetext}
\begin{eqnarray}
    E_m &=&  \sum_{j > i} \left(t_{ij} \, \langle c_i^\dagger c_j \rangle + \mathrm{h.c.} \right) + \sum_{i \neq j}
    \left( \Delta_{ij} \, \langle c_i^\dagger c_j^\dagger \rangle + \mathrm{h.c.} \right)  +\sum_i \mu_i \langle c^\dagger_i c_i \rangle \nonumber \\
    &=&  \sum_{j > i} t_{ij} \, \langle c_i^\dagger c_j \rangle + \sum_{j > i} t_{ij}^* \, \langle c_j^\dagger c_i \rangle  + \sum_{i \neq j} \Delta_{ij} \, \langle c_i^\dagger c_j^\dagger \rangle + \sum_{i \neq j} \Delta_{ij}^* \, \langle c_j c_i \rangle  +\sum_i \mu_i \langle c^\dagger_i c_i \rangle  \nonumber \\
    &=&  \frac{1}{2}\sum_{j > i} t_{ij} \, \langle c_i^\dagger c_j \rangle + \frac{1}{2}\sum_{j > i} t_{ij} \, \langle c_i^\dagger c_j \rangle + \frac{1}{2}\sum_{j > i} t_{ij}^* \, \langle c_j^\dagger c_i \rangle + \frac{1}{2}\sum_{j > i} t_{ij}^* \, \langle c_j^\dagger c_i \rangle  \nonumber \\ 
    &&+ \frac{1}{2}\sum_{i \neq j} \Delta_{ij} \, \langle c_i^\dagger c_j^\dagger \rangle + \frac{1}{2}\sum_{i \neq j} \Delta_{ij} \, \langle c_i^\dagger c_j^\dagger \rangle + \frac{1}{2}\sum_{i \neq j} \Delta_{ij}^* \, \langle c_j c_i \rangle  + \frac{1}{2}\sum_{i \neq j} \Delta_{ij}^* \, \langle c_j c_i \rangle  +\frac{1}{2}\sum_i \mu_i \langle c^\dagger_i c_i \rangle +\frac{1}{2}\sum_i \mu_i \langle c^\dagger_i c_i \rangle  \nonumber \\
    &=&  \frac{1}{2}\sum_{j > i} t_{ij} \, \langle c_i^\dagger c_j \rangle - \frac{1}{2}\sum_{j > i} t_{ij} \, \langle c_j c_i^\dagger \rangle + \frac{1}{2}\sum_{j > i} t_{ij}^* \, \langle c_j^\dagger c_i \rangle - \frac{1}{2}\sum_{j > i} t_{ij}^* \, \langle  c_i c_j^\dagger \rangle  \nonumber \\ 
    && + \frac{1}{2}\sum_{i \neq j} \Delta_{ij} \, \langle c_i^\dagger c_j^\dagger \rangle - \frac{1}{2}\sum_{i \neq j} \Delta_{ij} \, \langle c_j^\dagger c_i^\dagger \rangle + \frac{1}{2}\sum_{i \neq j} \Delta_{ij}^* \, \langle c_j c_i \rangle  - \frac{1}{2}\sum_{i \neq j} \Delta_{ij}^* \, \langle c_i c_j \rangle + \frac{1}{2}\sum_i \mu_i \langle c^\dagger_i c_i \rangle +\frac{1}{2}\sum_i \mu_i \langle 1-c_ic^\dagger_i \rangle  \nonumber \\
    &=&  \frac{1}{2}\sum_{j > i} t_{ij} \, \langle c_i^\dagger c_j \rangle - \frac{1}{2}\sum_{j > i} t_{ij} \, \langle c_j c_i^\dagger \rangle + \frac{1}{2}\sum_{j > i} t_{ij}^* \, \langle c_j^\dagger c_i \rangle - \frac{1}{2}\sum_{j > i} t_{ij}^* \, \langle  c_i c_j^\dagger \rangle  \nonumber \\ 
    && + \frac{1}{2}\sum_{i \neq j} \Delta_{ij} \, \langle c_i^\dagger c_j^\dagger \rangle - \frac{1}{2}\sum_{i \neq j} \Delta_{ij} \, \langle c_j^\dagger c_i^\dagger \rangle + \frac{1}{2}\sum_{i \neq j} \Delta_{ij}^* \, \langle c_j c_i \rangle  - \frac{1}{2}\sum_{i \neq j} \Delta_{ij}^* \, \langle c_i c_j \rangle + \frac{1}{2}\sum_i \mu_i \langle c^\dagger_i c_i \rangle -\frac{1}{2}\sum_i \mu_i \langle c_ic^\dagger_i \rangle + \frac{1}{2}\sum_i \mu_i  \nonumber \\
    \label{eqn:Em}
\end{eqnarray}
\end{widetext}
We want to evaluate $\tilde{h}_m = -2 \frac{\partial E_m}{\partial(\Gamma^{\mathrm{T}})_{m,n}}$, for which we again have to evaluate three independent terms as the rest of the terms will be related via symmetry. We first evaluate the diagonal term, the off-diagonal hopping and pairing term as to get,

\begin{widetext}
\begin{eqnarray}
    -2 \frac{\partial E_m}{\partial\langle c_m c^\dagger_m\rangle} &=& -2\times-\frac{1}{2} \sum_i \mu_i \delta_{m,i} =  \mu_m \\
    -2 \frac{\partial E_m}{\partial\langle c_n c^\dagger_m\rangle} &=& -2\times-\frac{1}{2}\sum_{j > i} t_{i,j} \delta_{n,j}\delta_{m,i}  -2\times-\frac{1}{2}\sum_{j > i} t_{i,j}^* \delta_{n,i}\delta_{m,j}= t_{m,n} +t_{n,m}^* \\
    -2 \frac{\partial E_m}{\partial\langle c^\dagger_n c^\dagger_m\rangle} &=& -2\times\frac{1}{2}\sum_{j > i} \Delta_{i,j} \delta_{n,i}\delta_{m,j}  -2\times-\frac{1}{2}\sum_{j > i} \Delta_{i,j} \delta_{n,j}\delta_{m,i}= -\Delta_{n,m} +\Delta_{m,n} \\
\end{eqnarray}
\end{widetext}
Therefore, for the mixer Hamiltonian $\tilde{h} = \tilde{h}_m$ in matrix form is BdG like,
\begin{equation}
\tilde{h}_m =
\begin{pmatrix}
\mu & t & 0 & \Delta \\
t^* & \mu & -\Delta & 0\\
0 & -\Delta^* & -\mu & -t^* \\
\Delta^* & 0 & -t & -\mu \\
\end{pmatrix},
\label{eqn:htildem}
\end{equation}
where $\mu = \mu_i, t = t_{i,j}, t^*  = t^*_{i,j}, \Delta = \Delta_{i,j}$.

\subsection{The Flow Equations for the Constrained Problem}
\label{sec:sm_constrained_flow}

In this section, we outline the combined flow equations for the fermionic covariance matrix $\Gamma$ and the continuous slack variables $\vec{x}$ for the constrained problem. The algorithm does not implement a continuous physical annealing process. 
Instead, for a discrete sequence $t_m \in [0,1]$, we perform imaginary–time relaxation at fixed $t_m$ until convergence. 
The converged state at step $m$ is then used as the initial condition for step $m+1$. 
Thus the method is a continuation scheme composed of local imaginary–time flows.
For fixed $t_m$ and $x$, we define the interpolating (or annealing) Hamiltonian as,

\begin{equation}
H(t_m;\Gamma,x)
=
(1 - t_m)\, \tilde{h}_{m}
+
t_m\, \tilde{h}_{p}(\Gamma,x).
\end{equation}

The covariance matrix evolves according to the nonlinear imaginary–time equation
\begin{equation}
\frac{d\Gamma}{d\tau}
=
H(t_m;\Gamma,x)\Gamma
+
\Gamma H(t_m;\Gamma,x)
-
2\Gamma H(t_m;\Gamma,x)\Gamma.
\end{equation}

We next derive an equation for the slack variables $\vec{x}$. Starting from the fermionized energy functional in Eq.~\eqref{eq:energy_fermionization}, the energy as a function of fermionic occupations $\vec{n}$ and slack variables $\vec{x}$ reads
\begin{equation}
    E(\vec{n}, \vec{x}) = \sum_{ij} V_{ij} n_i n_j 
    + \sum_j \bar{\mu}_j(\vec{x}) n_j 
    + E_1(\vec{x}) + E_0,
    \label{eq:energy_fermionization_full}
\end{equation}
where

\begin{align}
\bar{\mu}_j (\vec{x}) &= -\sum_i V_{ij} + 4\sum_\alpha\lambda_\alpha A_{\alpha j} (x_\alpha^2 - B_\alpha) + 2h_j,\\
E_1 (\vec{x}) &= \sum_\alpha \lambda_\alpha (x_\alpha^2 - B_\alpha)^2 - \sum_{\alpha} 2 \lambda_\alpha \left(\sum_j A_{\alpha j}\right)(x_\alpha^2 - B_\alpha)
\end{align}

and $n_i = \Gamma_{i+L,i+L}$ denotes the fermionic occupation extracted from the single-particle correlation matrix $\Gamma$.

Focusing on a single slack $x_\alpha$, the $x_\alpha$-dependent part of the energy $ \tilde{E}(\vec{n}, x_\alpha)$ is,
\begin{widetext}
\begin{equation}
\begin{aligned}
    \tilde{E}(\vec{n}, x_\alpha) &= \underbrace{\sum_j 4 \lambda_\alpha A_{\alpha j} (x_\alpha^2 - B_\alpha) n_j}_{\text{from $\bar{\mu}_j n_j$}} 
    + \underbrace{\lambda_\alpha (x_\alpha^2 - B_\alpha)^2 - 2 \lambda_\alpha \Big(\sum_j A_{\alpha j}\Big) (x_\alpha^2 - B_\alpha)}_{\text{from $E_1(x_\alpha)$}} \\
    &= \lambda_\alpha (x_\alpha^2 - B_\alpha)^2 + 2 \lambda_\alpha (x_\alpha^2 - B_\alpha) \sum_j A_{\alpha j} (2 n_j - 1) .
\end{aligned}
\label{eq:energy_xalpha}
\end{equation}
\end{widetext}

The derivative of Eq.~\eqref{eq:energy_xalpha} with respect to $x_\alpha$ gives,
\begin{widetext}
\begin{align}
    \frac{\partial \tilde{E}}{\partial x_\alpha} &= \frac{d}{dx_\alpha} \Big[ \lambda_\alpha (x_\alpha^2 - B_\alpha)^2 + 2 \lambda_\alpha (x_\alpha^2 - B_\alpha) \sum_j A_{\alpha j} (2 n_j - 1) \Big] \\
    &= 4 \lambda_\alpha x_\alpha (x_\alpha^2 - B_\alpha) + 4 \lambda_\alpha x_\alpha \sum_j A_{\alpha j} (2 n_j - 1) \\
    &= 4 \lambda_\alpha x_\alpha \left[ \sum_j A_{\alpha j} (2 n_j - 1) + x_\alpha^2 - B_\alpha \right].
\end{align}
\end{widetext}

Multiplying by the annealing parameter $t_m$ and taking the negative gradient (imaginary-time evolution), the evolution equation for $x_\alpha$ becomes
\begin{widetext}
\begin{equation}
    \frac{d x_\alpha}{d \tau} = - t_m \frac{\partial \tilde{E}}{\partial x_\alpha} 
    = - 4 t_m \, \lambda_\alpha \, x_\alpha \, \Big[ \sum_j A_{\alpha j} (2 n_j - 1) + x_\alpha^2 - B_\alpha \Big], 
    \quad n_j = \Gamma_{j+L,j+L}.
    \label{eq:dx_dtau_final}
\end{equation}
\end{widetext}

Equation~\eqref{eq:dx_dtau_final} explicitly relates the slack evolution to the fermionic occupations extracted from $\Gamma$ and incorporates the annealing schedule $t_m$. Each imaginary-time step uses the last state of $x_\alpha$ and $\Gamma$ as the initial condition for the next step, reflecting the sequential flow used in the BdG annealing simulation.

The complete coupled system at fixed $t_m$ is therefore
\begin{equation}
\begin{aligned}
\frac{d\Gamma}{d\tau}
&=
H(t_m;\Gamma,x)\Gamma
+
\Gamma H(t_m;\Gamma,x)
-
2\Gamma H(t_m;\Gamma,x)\Gamma,
\\[6pt]
    \frac{d x_\alpha}{d \tau} &= - 4 t_m \, \lambda_\alpha \, x_\alpha \, \Big[ \sum_j A_{\alpha j} (2 \Gamma_{j+L,j+L} - 1) + x_\alpha^2 - B_\alpha \Big]
\\[6pt]
\end{aligned}
\end{equation}

After convergence at $t_m$, the resulting $(\Gamma,x)$ serves as the initial condition for the next value of $t_m$. 
Only after the final step do we reconstruct the classical configuration via
\begin{equation}
Z_i = 2 n_i - 1.
\end{equation}

\begin{figure}[t]
\centering
\includegraphics[width=1.0\columnwidth]{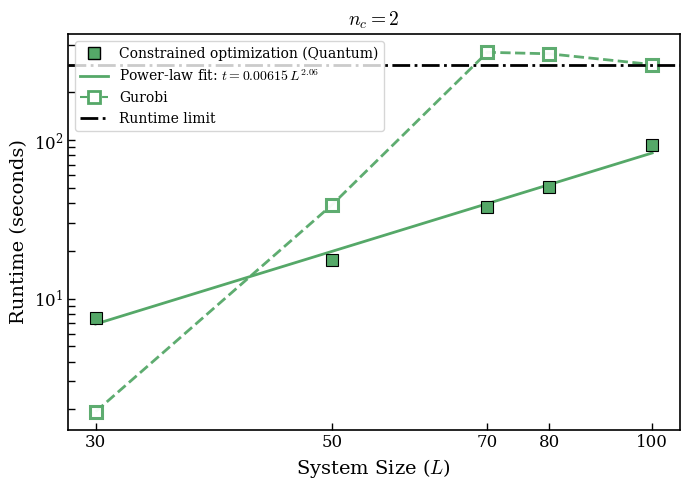}
\caption{Runtime of C-FGA as a function of system size $L$, together with a fitted power law $t = 0.00615\,L^{2.06}$, showing sub-cubic scaling lower than the $\mathcal{O}(L^3)$ bound imposed by the underlying matrix operations.}
\label{fig:cfgaruntimewss}
\end{figure}

\subsection{Parity-Sector Initialization}
\label{sec:parityinit}

The BdG evolution preserves fermion parity. Consequently, a fermionic
Gaussian state evolved from a reference state remains confined to the
parity sector of that reference state. Since classical spin
configurations mapped to fermionic occupation states can belong to
either even- or odd-parity sectors, restricting the evolution to a
single sector may exclude the optimal solution. We therefore perform
the annealing protocol independently in both parity sectors and retain
the lower-energy final configuration.

For the even-parity sector, the covariance matrix is initialized as
\begin{equation}
\Gamma^{(\mathrm{even})}_0 =
\begin{pmatrix}
\mathbb{I}_L & \mathbf{0} \\
\mathbf{0} & \mathbf{0}
\end{pmatrix},
\end{equation}
corresponding to the fermionic vacuum reference state.

For the odd-parity sector, the reference state contains a single
fermionic excitation, yielding
\begin{equation}
\Gamma^{(\mathrm{odd})}_0 =
\begin{pmatrix}
\mathbb{I}_L - e_{11} & \mathbf{0} \\
\mathbf{0} & e_{11}
\end{pmatrix},
\end{equation}
where $e_{11}$ denotes the matrix with a single nonzero entry in the
$(1,1)$ position.

Parity can equivalently be characterized in the Majorana basis through
the Pfaffian of the covariance matrix,
\begin{equation}
P=\mathrm{Pf}(\Gamma_M).
\end{equation}
Starting from an even-parity covariance matrix $\Gamma_M$, an
odd-parity covariance matrix may be constructed as
\begin{equation}
\Gamma'_M=S\Gamma_M S^{T},
\qquad
S=\mathrm{diag}(1,\ldots,1,-1),
\end{equation}
for which
\begin{equation}
\mathrm{Pf}(\Gamma'_M)
=
\det(S)\,\mathrm{Pf}(\Gamma_M)
=
-\mathrm{Pf}(\Gamma_M),
\end{equation}
thereby reversing the fermion parity.

\subsection{Runtime Scaling with System Size}
\label{sec:runtimescalingwss}

The dominant per-step cost in the C-FGA flow, Eq.~\eqref{eq:coupled_flow}, comes from the matrix products $H\Gamma$, $\Gamma H$, and $\Gamma H \Gamma$ for the $2L\times2L$ covariance and Hamiltonian matrices, which scale as $\mathcal{O}(L^3)$. If the number of imaginary-time and annealing steps were independent of $L$, the total runtime would therefore be expected to scale as $\mathcal{O}(L^3)$. Empirically, however, the fitted runtime scaling is milder, $t \sim L^{2.06}$ (Fig.~\ref{fig:cfgaruntimewss}), consistent with the sub-cubic exponents found across constraint counts in the main text. We attribute this to finite-size effects in the fitted range together with the adaptive step-size controller, which reduces the number of imaginary-time steps needed for convergence as $L$ grows, partially offsetting the $\mathcal{O}(L^3)$ per-step cost.


\begin{thebibliography}{39}%
\makeatletter
\providecommand \@ifxundefined [1]{%
 \@ifx{#1\undefined}
}%
\providecommand \@ifnum [1]{%
 \ifnum #1\expandafter \@firstoftwo
 \else \expandafter \@secondoftwo
 \fi
}%
\providecommand \@ifx [1]{%
 \ifx #1\expandafter \@firstoftwo
 \else \expandafter \@secondoftwo
 \fi
}%
\providecommand \natexlab [1]{#1}%
\providecommand \enquote  [1]{``#1''}%
\providecommand \bibnamefont  [1]{#1}%
\providecommand \bibfnamefont [1]{#1}%
\providecommand \citenamefont [1]{#1}%
\providecommand \href@noop [0]{\@secondoftwo}%
\providecommand \href [0]{\begingroup \@sanitize@url \@href}%
\providecommand \@href[1]{\@@startlink{#1}\@@href}%
\providecommand \@@href[1]{\endgroup#1\@@endlink}%
\providecommand \@sanitize@url [0]{\catcode `\\12\catcode `\$12\catcode `\&12\catcode `\#12\catcode `\^12\catcode `\_12\catcode `\%12\relax}%
\providecommand \@@startlink[1]{}%
\providecommand \@@endlink[0]{}%
\providecommand \url  [0]{\begingroup\@sanitize@url \@url }%
\providecommand \@url [1]{\endgroup\@href {#1}{\urlprefix }}%
\providecommand \urlprefix  [0]{URL }%
\providecommand \Eprint [0]{\href }%
\providecommand \doibase [0]{https://doi.org/}%
\providecommand \selectlanguage [0]{\@gobble}%
\providecommand \bibinfo  [0]{\@secondoftwo}%
\providecommand \bibfield  [0]{\@secondoftwo}%
\providecommand \translation [1]{[#1]}%
\providecommand \BibitemOpen [0]{}%
\providecommand \bibitemStop [0]{}%
\providecommand \bibitemNoStop [0]{.\EOS\space}%
\providecommand \EOS [0]{\spacefactor3000\relax}%
\providecommand \BibitemShut  [1]{\csname bibitem#1\endcsname}%
\let\auto@bib@innerbib\@empty
\bibitem [{\citenamefont {Mehta}\ and\ \citenamefont {Grosan}(2015)}]{Mehta2015}%
  \BibitemOpen
  \bibfield  {author} {\bibinfo {author} {\bibfnamefont {D.}~\bibnamefont {Mehta}}\ and\ \bibinfo {author} {\bibfnamefont {C.}~\bibnamefont {Grosan}},\ }in\ \href {https://doi.org/10.1109/cec.2015.7257223} {\emph {\bibinfo {booktitle} {2015 IEEE Congress on Evolutionary Computation (CEC)}}}\ (\bibinfo  {publisher} {IEEE},\ \bibinfo {year} {2015})\ p.\ \bibinfo {pages} {2697–2704}\BibitemShut {NoStop}%
\bibitem [{\citenamefont {Koch}\ \emph {et~al.}(2025)\citenamefont {Koch}, \citenamefont {Neira}, \citenamefont {Chen}, \citenamefont {Cortiana}, \citenamefont {Egger}, \citenamefont {Heese}, \citenamefont {Hegade}, \citenamefont {Cadavid}, \citenamefont {Huang}, \citenamefont {Itoko}, \citenamefont {Kleinert}, \citenamefont {Xavier}, \citenamefont {Mohseni}, \citenamefont {Montanez-Barrera}, \citenamefont {Nakano}, \citenamefont {Nannicini}, \citenamefont {O'Meara}, \citenamefont {Pauckert}, \citenamefont {Proissl}, \citenamefont {Ramesh}, \citenamefont {Schicker}, \citenamefont {Shimada}, \citenamefont {Takeori}, \citenamefont {Valls}, \citenamefont {Van~Bulck}, \citenamefont {Woerner},\ and\ \citenamefont {Zoufal}}]{Koch2025}%
  \BibitemOpen
  \bibfield  {author} {\bibinfo {author} {\bibfnamefont {T.}~\bibnamefont {Koch}}, \bibinfo {author} {\bibfnamefont {D.~E.~B.}\ \bibnamefont {Neira}}, \bibinfo {author} {\bibfnamefont {Y.}~\bibnamefont {Chen}}, \bibinfo {author} {\bibfnamefont {G.}~\bibnamefont {Cortiana}}, \bibinfo {author} {\bibfnamefont {D.~J.}\ \bibnamefont {Egger}}, \bibinfo {author} {\bibfnamefont {R.}~\bibnamefont {Heese}}, \bibinfo {author} {\bibfnamefont {N.~N.}\ \bibnamefont {Hegade}}, \bibinfo {author} {\bibfnamefont {A.~G.}\ \bibnamefont {Cadavid}}, \bibinfo {author} {\bibfnamefont {R.}~\bibnamefont {Huang}}, \bibinfo {author} {\bibfnamefont {T.}~\bibnamefont {Itoko}}, \bibinfo {author} {\bibfnamefont {T.}~\bibnamefont {Kleinert}}, \bibinfo {author} {\bibfnamefont {P.~M.}\ \bibnamefont {Xavier}}, \bibinfo {author} {\bibfnamefont {N.}~\bibnamefont {Mohseni}}, \bibinfo {author} {\bibfnamefont {J.~A.}\ \bibnamefont {Montanez-Barrera}}, \bibinfo {author} {\bibfnamefont {K.}~\bibnamefont {Nakano}}, \bibinfo {author} {\bibfnamefont
  {G.}~\bibnamefont {Nannicini}}, \bibinfo {author} {\bibfnamefont {C.}~\bibnamefont {O'Meara}}, \bibinfo {author} {\bibfnamefont {J.}~\bibnamefont {Pauckert}}, \bibinfo {author} {\bibfnamefont {M.}~\bibnamefont {Proissl}}, \bibinfo {author} {\bibfnamefont {A.}~\bibnamefont {Ramesh}}, \bibinfo {author} {\bibfnamefont {M.}~\bibnamefont {Schicker}}, \bibinfo {author} {\bibfnamefont {N.}~\bibnamefont {Shimada}}, \bibinfo {author} {\bibfnamefont {M.}~\bibnamefont {Takeori}}, \bibinfo {author} {\bibfnamefont {V.}~\bibnamefont {Valls}}, \bibinfo {author} {\bibfnamefont {D.}~\bibnamefont {Van~Bulck}}, \bibinfo {author} {\bibfnamefont {S.}~\bibnamefont {Woerner}},\ and\ \bibinfo {author} {\bibfnamefont {C.}~\bibnamefont {Zoufal}},\ }\href {https://doi.org/10.48550/ARXIV.2504.03832} {\bibinfo {title} {Quantum optimization benchmarking library - the intractable decathlon}} (\bibinfo {year} {2025}),\ \Eprint {https://arxiv.org/abs/2504.03832} {arXiv:2504.03832} \BibitemShut {NoStop}%
\bibitem [{\citenamefont {Amara}\ \emph {et~al.}(1993)\citenamefont {Amara}, \citenamefont {Hsu},\ and\ \citenamefont {Straub}}]{Amara1993}%
  \BibitemOpen
  \bibfield  {author} {\bibinfo {author} {\bibfnamefont {P.}~\bibnamefont {Amara}}, \bibinfo {author} {\bibfnamefont {D.}~\bibnamefont {Hsu}},\ and\ \bibinfo {author} {\bibfnamefont {J.~E.}\ \bibnamefont {Straub}},\ }\href {https://doi.org/10.1021/j100127a023} {\bibfield  {journal} {\bibinfo  {journal} {J. Phys. Chem.}\ }\textbf {\bibinfo {volume} {97}},\ \bibinfo {pages} {6715} (\bibinfo {year} {1993})}\BibitemShut {NoStop}%
\bibitem [{\citenamefont {Mugel}\ \emph {et~al.}(2022)\citenamefont {Mugel}, \citenamefont {Kuchkovsky}, \citenamefont {S{\'a}nchez}, \citenamefont {Fern{\'a}ndez-Lorenzo}, \citenamefont {Luis-Hita}, \citenamefont {Lizaso},\ and\ \citenamefont {Or{\'u}s}}]{Mugel2022}%
  \BibitemOpen
  \bibfield  {author} {\bibinfo {author} {\bibfnamefont {S.}~\bibnamefont {Mugel}}, \bibinfo {author} {\bibfnamefont {C.}~\bibnamefont {Kuchkovsky}}, \bibinfo {author} {\bibfnamefont {E.}~\bibnamefont {S{\'a}nchez}}, \bibinfo {author} {\bibfnamefont {S.}~\bibnamefont {Fern{\'a}ndez-Lorenzo}}, \bibinfo {author} {\bibfnamefont {J.}~\bibnamefont {Luis-Hita}}, \bibinfo {author} {\bibfnamefont {E.}~\bibnamefont {Lizaso}},\ and\ \bibinfo {author} {\bibfnamefont {R.}~\bibnamefont {Or{\'u}s}},\ }\href {https://doi.org/10.1103/PhysRevResearch.4.013006} {\bibfield  {journal} {\bibinfo  {journal} {Physical Review Research}\ }\textbf {\bibinfo {volume} {4}},\ \bibinfo {pages} {013006} (\bibinfo {year} {2022})}\BibitemShut {NoStop}%
\bibitem [{\citenamefont {Luchnikov}\ \emph {et~al.}(2024)\citenamefont {Luchnikov}, \citenamefont {Tiunov}, \citenamefont {Haug},\ and\ \citenamefont {Aolita}}]{Luchnikov2024}%
  \BibitemOpen
  \bibfield  {author} {\bibinfo {author} {\bibfnamefont {I.~A.}\ \bibnamefont {Luchnikov}}, \bibinfo {author} {\bibfnamefont {E.~S.}\ \bibnamefont {Tiunov}}, \bibinfo {author} {\bibfnamefont {T.}~\bibnamefont {Haug}},\ and\ \bibinfo {author} {\bibfnamefont {L.}~\bibnamefont {Aolita}},\ }\href {https://doi.org/10.48550/ARXIV.2409.12240} {\bibinfo {title} {Large-scale quantum annealing simulation with tensor networks and belief propagation}} (\bibinfo {year} {2024}),\ \Eprint {https://arxiv.org/abs/2409.12240} {arXiv:2409.12240} \BibitemShut {NoStop}%
\bibitem [{\citenamefont {Zhao}\ and\ \citenamefont {Li}(2025)}]{Zhao2025}%
  \BibitemOpen
  \bibfield  {author} {\bibinfo {author} {\bibfnamefont {M.~B.}\ \bibnamefont {Zhao}}\ and\ \bibinfo {author} {\bibfnamefont {F.}~\bibnamefont {Li}},\ }\href {https://doi.org/10.2478/qic-2025-0023} {\bibfield  {journal} {\bibinfo  {journal} {Quantum Information \& Computation}\ }\textbf {\bibinfo {volume} {25}},\ \bibinfo {pages} {397} (\bibinfo {year} {2025})}\BibitemShut {NoStop}%
\bibitem [{\citenamefont {Hidayat}\ \emph {et~al.}(2025)\citenamefont {Hidayat}, \citenamefont {Maulidevi},\ and\ \citenamefont {Surendro}}]{Hidayat2025}%
  \BibitemOpen
  \bibfield  {author} {\bibinfo {author} {\bibfnamefont {W.}~\bibnamefont {Hidayat}}, \bibinfo {author} {\bibfnamefont {N.~U.}\ \bibnamefont {Maulidevi}},\ and\ \bibinfo {author} {\bibfnamefont {K.}~\bibnamefont {Surendro}},\ }in\ \href {https://doi.org/10.1145/3731806.3731856} {\emph {\bibinfo {booktitle} {Proceedings of the 2025 14th International Conference on Software and Computer Applications}}},\ \bibinfo {series and number} {ICSCA '25}\ (\bibinfo  {publisher} {ACM},\ \bibinfo {address} {Kuala Lumpur, Malaysia},\ \bibinfo {year} {2025})\ pp.\ \bibinfo {pages} {267--272}\BibitemShut {NoStop}%
\bibitem [{\citenamefont {Goto}\ \emph {et~al.}(2019)\citenamefont {Goto}, \citenamefont {Tatsumura},\ and\ \citenamefont {Dixon}}]{Goto2019}%
  \BibitemOpen
  \bibfield  {author} {\bibinfo {author} {\bibfnamefont {H.}~\bibnamefont {Goto}}, \bibinfo {author} {\bibfnamefont {K.}~\bibnamefont {Tatsumura}},\ and\ \bibinfo {author} {\bibfnamefont {A.~R.}\ \bibnamefont {Dixon}},\ }\href {https://doi.org/10.1126/sciadv.aav2372} {\bibfield  {journal} {\bibinfo  {journal} {Science Advances}\ }\textbf {\bibinfo {volume} {5}},\ \bibinfo {pages} {eaav2372} (\bibinfo {year} {2019})}\BibitemShut {NoStop}%
\bibitem [{\citenamefont {Goto}(2019)}]{GotoQBM2019}%
  \BibitemOpen
  \bibfield  {author} {\bibinfo {author} {\bibfnamefont {H.}~\bibnamefont {Goto}},\ }\href {https://doi.org/10.7566/JPSJ.88.061015} {\bibfield  {journal} {\bibinfo  {journal} {Journal of the Physical Society of Japan}\ }\textbf {\bibinfo {volume} {88}},\ \bibinfo {pages} {061015} (\bibinfo {year} {2019})}\BibitemShut {NoStop}%
\bibitem [{\citenamefont {Chen}\ \emph {et~al.}(2025)\citenamefont {Chen}, \citenamefont {Kent}, \citenamefont {Sels},\ and\ \citenamefont {Morone}}]{Chen2025}%
  \BibitemOpen
  \bibfield  {author} {\bibinfo {author} {\bibfnamefont {D.}~\bibnamefont {Chen}}, \bibinfo {author} {\bibfnamefont {A.~D.}\ \bibnamefont {Kent}}, \bibinfo {author} {\bibfnamefont {D.}~\bibnamefont {Sels}},\ and\ \bibinfo {author} {\bibfnamefont {F.}~\bibnamefont {Morone}},\ }\href {https://doi.org/10.1103/PhysRevResearch.7.013129} {\bibfield  {journal} {\bibinfo  {journal} {Physical Review Research}\ }\textbf {\bibinfo {volume} {7}},\ \bibinfo {pages} {013129} (\bibinfo {year} {2025})}\BibitemShut {NoStop}%
\bibitem [{\citenamefont {Hao}\ \emph {et~al.}(2022)\citenamefont {Hao}, \citenamefont {Huang}, \citenamefont {Jia},\ and\ \citenamefont {Peng}}]{Hao2022}%
  \BibitemOpen
  \bibfield  {author} {\bibinfo {author} {\bibfnamefont {T.}~\bibnamefont {Hao}}, \bibinfo {author} {\bibfnamefont {X.}~\bibnamefont {Huang}}, \bibinfo {author} {\bibfnamefont {C.}~\bibnamefont {Jia}},\ and\ \bibinfo {author} {\bibfnamefont {C.}~\bibnamefont {Peng}},\ }\href {https://doi.org/10.3389/fphy.2022.906590} {\bibfield  {journal} {\bibinfo  {journal} {Frontiers in Physics}\ }\textbf {\bibinfo {volume} {10}},\ \bibinfo {pages} {906590} (\bibinfo {year} {2022})}\BibitemShut {NoStop}%
\bibitem [{\citenamefont {Layden}\ \emph {et~al.}(2023)\citenamefont {Layden}, \citenamefont {Mazzola}, \citenamefont {Mishmash}, \citenamefont {Motta}, \citenamefont {Wocjan}, \citenamefont {Kim},\ and\ \citenamefont {Sheldon}}]{Layden2023}%
  \BibitemOpen
  \bibfield  {author} {\bibinfo {author} {\bibfnamefont {D.}~\bibnamefont {Layden}}, \bibinfo {author} {\bibfnamefont {G.}~\bibnamefont {Mazzola}}, \bibinfo {author} {\bibfnamefont {R.~V.}\ \bibnamefont {Mishmash}}, \bibinfo {author} {\bibfnamefont {M.}~\bibnamefont {Motta}}, \bibinfo {author} {\bibfnamefont {P.}~\bibnamefont {Wocjan}}, \bibinfo {author} {\bibfnamefont {J.-S.}\ \bibnamefont {Kim}},\ and\ \bibinfo {author} {\bibfnamefont {S.}~\bibnamefont {Sheldon}},\ }\href {https://doi.org/10.1038/s41586-023-06095-4} {\bibfield  {journal} {\bibinfo  {journal} {Nature}\ }\textbf {\bibinfo {volume} {619}},\ \bibinfo {pages} {282} (\bibinfo {year} {2023})}\BibitemShut {NoStop}%
\bibitem [{\citenamefont {Wang}\ \emph {et~al.}(2023)\citenamefont {Wang}, \citenamefont {Ebler}, \citenamefont {Wong}, \citenamefont {Hui},\ and\ \citenamefont {Sun}}]{Wang2023}%
  \BibitemOpen
  \bibfield  {author} {\bibinfo {author} {\bibfnamefont {J.}~\bibnamefont {Wang}}, \bibinfo {author} {\bibfnamefont {D.}~\bibnamefont {Ebler}}, \bibinfo {author} {\bibfnamefont {K.~Y.~M.}\ \bibnamefont {Wong}}, \bibinfo {author} {\bibfnamefont {D.~S.~W.}\ \bibnamefont {Hui}},\ and\ \bibinfo {author} {\bibfnamefont {J.}~\bibnamefont {Sun}},\ }\href {https://doi.org/10.1038/s41467-023-37695-3} {\bibfield  {journal} {\bibinfo  {journal} {Nature Communications}\ }\textbf {\bibinfo {volume} {14}},\ \bibinfo {pages} {2510} (\bibinfo {year} {2023})}\BibitemShut {NoStop}%
\bibitem [{\citenamefont {Zeng}\ \emph {et~al.}(2024)\citenamefont {Zeng}, \citenamefont {Cui}, \citenamefont {Liu}, \citenamefont {Wang}, \citenamefont {Mosharev},\ and\ \citenamefont {Yung}}]{Zeng2024}%
  \BibitemOpen
  \bibfield  {author} {\bibinfo {author} {\bibfnamefont {Q.-G.}\ \bibnamefont {Zeng}}, \bibinfo {author} {\bibfnamefont {X.-P.}\ \bibnamefont {Cui}}, \bibinfo {author} {\bibfnamefont {B.}~\bibnamefont {Liu}}, \bibinfo {author} {\bibfnamefont {Y.}~\bibnamefont {Wang}}, \bibinfo {author} {\bibfnamefont {P.}~\bibnamefont {Mosharev}},\ and\ \bibinfo {author} {\bibfnamefont {M.-H.}\ \bibnamefont {Yung}},\ }\href {https://doi.org/10.1038/s42005-024-01705-7} {\bibfield  {journal} {\bibinfo  {journal} {Communications Physics}\ }\textbf {\bibinfo {volume} {7}},\ \bibinfo {pages} {249} (\bibinfo {year} {2024})}\BibitemShut {NoStop}%
\bibitem [{\citenamefont {Lucas}(2014)}]{Lucas2014}%
  \BibitemOpen
  \bibfield  {author} {\bibinfo {author} {\bibfnamefont {A.}~\bibnamefont {Lucas}},\ }\href {https://doi.org/10.3389/fphy.2014.00005} {\bibfield  {journal} {\bibinfo  {journal} {Frontiers in Physics}\ }\textbf {\bibinfo {volume} {2}},\ \bibinfo {pages} {5} (\bibinfo {year} {2014})}\BibitemShut {NoStop}%
\bibitem [{\citenamefont {Egger}\ \emph {et~al.}(2020)\citenamefont {Egger}, \citenamefont {Gambella}, \citenamefont {Mareček}, \citenamefont {McFaddin}, \citenamefont {Mevissen}, \citenamefont {Raymond}, \citenamefont {Simonetto}, \citenamefont {Woerner},\ and\ \citenamefont {Yndurain}}]{Egger2020}%
  \BibitemOpen
  \bibfield  {author} {\bibinfo {author} {\bibfnamefont {D.~J.}\ \bibnamefont {Egger}}, \bibinfo {author} {\bibfnamefont {C.}~\bibnamefont {Gambella}}, \bibinfo {author} {\bibfnamefont {J.}~\bibnamefont {Mareček}}, \bibinfo {author} {\bibfnamefont {S.}~\bibnamefont {McFaddin}}, \bibinfo {author} {\bibfnamefont {M.}~\bibnamefont {Mevissen}}, \bibinfo {author} {\bibfnamefont {R.}~\bibnamefont {Raymond}}, \bibinfo {author} {\bibfnamefont {A.}~\bibnamefont {Simonetto}}, \bibinfo {author} {\bibfnamefont {S.}~\bibnamefont {Woerner}},\ and\ \bibinfo {author} {\bibfnamefont {E.}~\bibnamefont {Yndurain}},\ }\href {https://doi.org/10.1109/TQE.2020.3030314} {\bibfield  {journal} {\bibinfo  {journal} {IEEE Transactions on Quantum Engineering}\ }\textbf {\bibinfo {volume} {1}},\ \bibinfo {pages} {3101724} (\bibinfo {year} {2020})}\BibitemShut {NoStop}%
\bibitem [{\citenamefont {Pal}\ \emph {et~al.}(2024)\citenamefont {Pal}, \citenamefont {Bhattacharya}, \citenamefont {Lee},\ and\ \citenamefont {Chakraborty}}]{Pal2024}%
  \BibitemOpen
  \bibfield  {author} {\bibinfo {author} {\bibfnamefont {S.}~\bibnamefont {Pal}}, \bibinfo {author} {\bibfnamefont {M.}~\bibnamefont {Bhattacharya}}, \bibinfo {author} {\bibfnamefont {S.-S.}\ \bibnamefont {Lee}},\ and\ \bibinfo {author} {\bibfnamefont {C.}~\bibnamefont {Chakraborty}},\ }\href {https://doi.org/10.1007/s12033-023-00765-4} {\bibfield  {journal} {\bibinfo  {journal} {Molecular Biotechnology}\ }\textbf {\bibinfo {volume} {66}},\ \bibinfo {pages} {163} (\bibinfo {year} {2024})}\BibitemShut {NoStop}%
\bibitem [{\citenamefont {Choi}(2008)}]{Choi2008}%
  \BibitemOpen
  \bibfield  {author} {\bibinfo {author} {\bibfnamefont {V.}~\bibnamefont {Choi}},\ }\href {https://doi.org/10.1007/s11128-008-0082-9} {\bibfield  {journal} {\bibinfo  {journal} {Quantum Information Processing}\ }\textbf {\bibinfo {volume} {7}},\ \bibinfo {pages} {193} (\bibinfo {year} {2008})}\BibitemShut {NoStop}%
\bibitem [{\citenamefont {Bowles}\ \emph {et~al.}(2022)\citenamefont {Bowles}, \citenamefont {Dauphin}, \citenamefont {Huembeli}, \citenamefont {Martinez},\ and\ \citenamefont {Acín}}]{Bowles2022QIA}%
  \BibitemOpen
  \bibfield  {author} {\bibinfo {author} {\bibfnamefont {J.}~\bibnamefont {Bowles}}, \bibinfo {author} {\bibfnamefont {A.}~\bibnamefont {Dauphin}}, \bibinfo {author} {\bibfnamefont {P.}~\bibnamefont {Huembeli}}, \bibinfo {author} {\bibfnamefont {J.}~\bibnamefont {Martinez}},\ and\ \bibinfo {author} {\bibfnamefont {A.}~\bibnamefont {Acín}},\ }\href {https://doi.org/10.1103/PhysRevApplied.18.034016} {\bibfield  {journal} {\bibinfo  {journal} {Physical Review Applied}\ }\textbf {\bibinfo {volume} {18}},\ \bibinfo {pages} {034016} (\bibinfo {year} {2022})}\BibitemShut {NoStop}%
\bibitem [{\citenamefont {Guaita}\ \emph {et~al.}(2021)\citenamefont {Guaita}, \citenamefont {Hackl}, \citenamefont {Shi}, \citenamefont {Demler},\ and\ \citenamefont {Cirac}}]{Guaita_2021}%
  \BibitemOpen
  \bibfield  {author} {\bibinfo {author} {\bibfnamefont {T.}~\bibnamefont {Guaita}}, \bibinfo {author} {\bibfnamefont {L.}~\bibnamefont {Hackl}}, \bibinfo {author} {\bibfnamefont {T.}~\bibnamefont {Shi}}, \bibinfo {author} {\bibfnamefont {E.}~\bibnamefont {Demler}},\ and\ \bibinfo {author} {\bibfnamefont {J.~I.}\ \bibnamefont {Cirac}},\ }\href {https://doi.org/10.1103/PhysRevResearch.3.023090} {\bibfield  {journal} {\bibinfo  {journal} {Phys. Rev. Res.}\ }\textbf {\bibinfo {volume} {3}},\ \bibinfo {pages} {023090} (\bibinfo {year} {2021})}\BibitemShut {NoStop}%
\bibitem [{\citenamefont {Schindler}\ \emph {et~al.}(2022)\citenamefont {Schindler}, \citenamefont {Guaita}, \citenamefont {Shi}, \citenamefont {Demler},\ and\ \citenamefont {Cirac}}]{SchindlerDemler2022}%
  \BibitemOpen
  \bibfield  {author} {\bibinfo {author} {\bibfnamefont {P.~M.}\ \bibnamefont {Schindler}}, \bibinfo {author} {\bibfnamefont {T.}~\bibnamefont {Guaita}}, \bibinfo {author} {\bibfnamefont {T.}~\bibnamefont {Shi}}, \bibinfo {author} {\bibfnamefont {E.}~\bibnamefont {Demler}},\ and\ \bibinfo {author} {\bibfnamefont {J.~I.}\ \bibnamefont {Cirac}},\ }\href {https://doi.org/10.1103/PhysRevLett.129.220401} {\bibfield  {journal} {\bibinfo  {journal} {Physical Review Letters}\ }\textbf {\bibinfo {volume} {129}},\ \bibinfo {pages} {220401} (\bibinfo {year} {2022})}\BibitemShut {NoStop}%
\bibitem [{\citenamefont {Fioroni}\ and\ \citenamefont {Savona}(2025)}]{FioroniSavona2025}%
  \BibitemOpen
  \bibfield  {author} {\bibinfo {author} {\bibfnamefont {L.}~\bibnamefont {Fioroni}}\ and\ \bibinfo {author} {\bibfnamefont {V.}~\bibnamefont {Savona}},\ }\href {https://doi.org/10.1038/s42005-025-02338-0} {\bibfield  {journal} {\bibinfo  {journal} {Communications Physics}\ }\textbf {\bibinfo {volume} {8}},\ \bibinfo {pages} {438} (\bibinfo {year} {2025})}\BibitemShut {NoStop}%
\bibitem [{\citenamefont {{Gurobi Optimization, LLC}}(2023)}]{Gurobi}%
  \BibitemOpen
  \bibfield  {author} {\bibinfo {author} {\bibnamefont {{Gurobi Optimization, LLC}}},\ }\href@noop {} {\bibinfo {title} {Gurobi optimizer reference manual}} (\bibinfo {year} {2023}),\ \bibinfo {note} {\url{https://www.gurobi.com}}\BibitemShut {NoStop}%
\bibitem [{\citenamefont {Browaeys}\ and\ \citenamefont {Lahaye}(2020)}]{Browaeys2020}%
  \BibitemOpen
  \bibfield  {author} {\bibinfo {author} {\bibfnamefont {A.}~\bibnamefont {Browaeys}}\ and\ \bibinfo {author} {\bibfnamefont {T.}~\bibnamefont {Lahaye}},\ }\href {https://doi.org/10.1038/s41567-019-0733-z} {\bibfield  {journal} {\bibinfo  {journal} {Nature Physics}\ }\textbf {\bibinfo {volume} {16}},\ \bibinfo {pages} {132–142} (\bibinfo {year} {2020})}\BibitemShut {NoStop}%
\bibitem [{\citenamefont {Scholl}\ \emph {et~al.}(2021)\citenamefont {Scholl}, \citenamefont {Schuler}, \citenamefont {Williams}, \citenamefont {Eberharter}, \citenamefont {Barredo}, \citenamefont {Schymik}, \citenamefont {Lienhard}, \citenamefont {Henry}, \citenamefont {Lang}, \citenamefont {L{\"a}uchli}, \citenamefont {Lahaye},\ and\ \citenamefont {Browaeys}}]{Scholl2021}%
  \BibitemOpen
  \bibfield  {author} {\bibinfo {author} {\bibfnamefont {P.}~\bibnamefont {Scholl}}, \bibinfo {author} {\bibfnamefont {M.}~\bibnamefont {Schuler}}, \bibinfo {author} {\bibfnamefont {H.~J.}\ \bibnamefont {Williams}}, \bibinfo {author} {\bibfnamefont {A.~A.}\ \bibnamefont {Eberharter}}, \bibinfo {author} {\bibfnamefont {D.}~\bibnamefont {Barredo}}, \bibinfo {author} {\bibfnamefont {K.-N.}\ \bibnamefont {Schymik}}, \bibinfo {author} {\bibfnamefont {V.}~\bibnamefont {Lienhard}}, \bibinfo {author} {\bibfnamefont {L.-P.}\ \bibnamefont {Henry}}, \bibinfo {author} {\bibfnamefont {T.~C.}\ \bibnamefont {Lang}}, \bibinfo {author} {\bibfnamefont {A.~M.}\ \bibnamefont {L{\"a}uchli}}, \bibinfo {author} {\bibfnamefont {T.}~\bibnamefont {Lahaye}},\ and\ \bibinfo {author} {\bibfnamefont {A.}~\bibnamefont {Browaeys}},\ }\href {https://doi.org/10.1038/s41586-021-03585-1} {\bibfield  {journal} {\bibinfo  {journal} {Nature}\ }\textbf {\bibinfo {volume} {595}},\ \bibinfo {pages} {233} (\bibinfo {year} {2021})}\BibitemShut
  {NoStop}%
\bibitem [{\citenamefont {Ebadi}\ \emph {et~al.}(2022)\citenamefont {Ebadi}, \citenamefont {Keesling}, \citenamefont {Cain}, \citenamefont {Wang}, \citenamefont {Levine}, \citenamefont {Bluvstein}, \citenamefont {Semeghini}, \citenamefont {Omran}, \citenamefont {Liu}, \citenamefont {Samajdar}, \citenamefont {Luo}, \citenamefont {Nash}, \citenamefont {Gao}, \citenamefont {Barak}, \citenamefont {Farhi}, \citenamefont {Sachdev}, \citenamefont {Gemelke}, \citenamefont {Zhou}, \citenamefont {Choi}, \citenamefont {Pichler}, \citenamefont {Wang}, \citenamefont {Greiner}, \citenamefont {Vuleti{\'c}},\ and\ \citenamefont {Lukin}}]{Ebadi2022}%
  \BibitemOpen
  \bibfield  {author} {\bibinfo {author} {\bibfnamefont {S.}~\bibnamefont {Ebadi}}, \bibinfo {author} {\bibfnamefont {A.}~\bibnamefont {Keesling}}, \bibinfo {author} {\bibfnamefont {M.}~\bibnamefont {Cain}}, \bibinfo {author} {\bibfnamefont {T.~T.}\ \bibnamefont {Wang}}, \bibinfo {author} {\bibfnamefont {H.}~\bibnamefont {Levine}}, \bibinfo {author} {\bibfnamefont {D.}~\bibnamefont {Bluvstein}}, \bibinfo {author} {\bibfnamefont {G.}~\bibnamefont {Semeghini}}, \bibinfo {author} {\bibfnamefont {A.}~\bibnamefont {Omran}}, \bibinfo {author} {\bibfnamefont {J.-G.}\ \bibnamefont {Liu}}, \bibinfo {author} {\bibfnamefont {R.}~\bibnamefont {Samajdar}}, \bibinfo {author} {\bibfnamefont {X.-Z.}\ \bibnamefont {Luo}}, \bibinfo {author} {\bibfnamefont {B.}~\bibnamefont {Nash}}, \bibinfo {author} {\bibfnamefont {X.}~\bibnamefont {Gao}}, \bibinfo {author} {\bibfnamefont {B.}~\bibnamefont {Barak}}, \bibinfo {author} {\bibfnamefont {E.}~\bibnamefont {Farhi}}, \bibinfo {author} {\bibfnamefont {S.}~\bibnamefont {Sachdev}},
  \bibinfo {author} {\bibfnamefont {N.}~\bibnamefont {Gemelke}}, \bibinfo {author} {\bibfnamefont {L.}~\bibnamefont {Zhou}}, \bibinfo {author} {\bibfnamefont {S.}~\bibnamefont {Choi}}, \bibinfo {author} {\bibfnamefont {H.}~\bibnamefont {Pichler}}, \bibinfo {author} {\bibfnamefont {S.}~\bibnamefont {Wang}}, \bibinfo {author} {\bibfnamefont {M.}~\bibnamefont {Greiner}}, \bibinfo {author} {\bibfnamefont {V.}~\bibnamefont {Vuleti{\'c}}},\ and\ \bibinfo {author} {\bibfnamefont {M.~D.}\ \bibnamefont {Lukin}},\ }\href {https://doi.org/10.1126/science.abo6587} {\bibfield  {journal} {\bibinfo  {journal} {Science}\ }\textbf {\bibinfo {volume} {376}},\ \bibinfo {pages} {1209} (\bibinfo {year} {2022})}\BibitemShut {NoStop}%
\bibitem [{\citenamefont {González-Cuadra}\ \emph {et~al.}(2023)\citenamefont {González-Cuadra}, \citenamefont {Bluvstein}, \citenamefont {Kalinowski}, \citenamefont {Kaubruegger}, \citenamefont {Maskara}, \citenamefont {Naldesi}, \citenamefont {Zache}, \citenamefont {Kaufman}, \citenamefont {Lukin}, \citenamefont {Pichler}, \citenamefont {Vermersch}, \citenamefont {Ye},\ and\ \citenamefont {Zoller}}]{GonzalezCuadra2023}%
  \BibitemOpen
  \bibfield  {author} {\bibinfo {author} {\bibfnamefont {D.}~\bibnamefont {González-Cuadra}}, \bibinfo {author} {\bibfnamefont {D.}~\bibnamefont {Bluvstein}}, \bibinfo {author} {\bibfnamefont {M.}~\bibnamefont {Kalinowski}}, \bibinfo {author} {\bibfnamefont {R.}~\bibnamefont {Kaubruegger}}, \bibinfo {author} {\bibfnamefont {N.}~\bibnamefont {Maskara}}, \bibinfo {author} {\bibfnamefont {P.}~\bibnamefont {Naldesi}}, \bibinfo {author} {\bibfnamefont {T.~V.}\ \bibnamefont {Zache}}, \bibinfo {author} {\bibfnamefont {A.~M.}\ \bibnamefont {Kaufman}}, \bibinfo {author} {\bibfnamefont {M.~D.}\ \bibnamefont {Lukin}}, \bibinfo {author} {\bibfnamefont {H.}~\bibnamefont {Pichler}}, \bibinfo {author} {\bibfnamefont {B.}~\bibnamefont {Vermersch}}, \bibinfo {author} {\bibfnamefont {J.}~\bibnamefont {Ye}},\ and\ \bibinfo {author} {\bibfnamefont {P.}~\bibnamefont {Zoller}},\ }\href {https://doi.org/10.1073/pnas.2304294120} {\bibfield  {journal} {\bibinfo  {journal} {Proceedings of the National Academy of Sciences}\ }\textbf
  {\bibinfo {volume} {120}},\ \bibinfo {pages} {e2304294120} (\bibinfo {year} {2023})}\BibitemShut {NoStop}%
\bibitem [{\citenamefont {Evered}\ \emph {et~al.}(2023)\citenamefont {Evered}, \citenamefont {Bluvstein}, \citenamefont {Kalinowski}, \citenamefont {Ebadi}, \citenamefont {Manovitz}, \citenamefont {Zhou}, \citenamefont {Li}, \citenamefont {Geim}, \citenamefont {Wang}, \citenamefont {Maskara}, \citenamefont {Levine}, \citenamefont {Semeghini}, \citenamefont {Greiner}, \citenamefont {Vuletić},\ and\ \citenamefont {Lukin}}]{Bluvstein2023}%
  \BibitemOpen
  \bibfield  {author} {\bibinfo {author} {\bibfnamefont {S.~J.}\ \bibnamefont {Evered}}, \bibinfo {author} {\bibfnamefont {D.}~\bibnamefont {Bluvstein}}, \bibinfo {author} {\bibfnamefont {M.}~\bibnamefont {Kalinowski}}, \bibinfo {author} {\bibfnamefont {S.}~\bibnamefont {Ebadi}}, \bibinfo {author} {\bibfnamefont {T.}~\bibnamefont {Manovitz}}, \bibinfo {author} {\bibfnamefont {H.}~\bibnamefont {Zhou}}, \bibinfo {author} {\bibfnamefont {S.~H.}\ \bibnamefont {Li}}, \bibinfo {author} {\bibfnamefont {A.~A.}\ \bibnamefont {Geim}}, \bibinfo {author} {\bibfnamefont {T.~T.}\ \bibnamefont {Wang}}, \bibinfo {author} {\bibfnamefont {N.}~\bibnamefont {Maskara}}, \bibinfo {author} {\bibfnamefont {H.}~\bibnamefont {Levine}}, \bibinfo {author} {\bibfnamefont {G.}~\bibnamefont {Semeghini}}, \bibinfo {author} {\bibfnamefont {M.}~\bibnamefont {Greiner}}, \bibinfo {author} {\bibfnamefont {V.}~\bibnamefont {Vuletić}},\ and\ \bibinfo {author} {\bibfnamefont {M.~D.}\ \bibnamefont {Lukin}},\ }\href
  {https://doi.org/10.1038/s41586-023-06481-y} {\bibfield  {journal} {\bibinfo  {journal} {Nature}\ }\textbf {\bibinfo {volume} {622}},\ \bibinfo {pages} {268} (\bibinfo {year} {2023})}\BibitemShut {NoStop}%
\bibitem [{\citenamefont {Jordan}\ and\ \citenamefont {Wigner}(1928)}]{Jordan1928}%
  \BibitemOpen
  \bibfield  {author} {\bibinfo {author} {\bibfnamefont {P.}~\bibnamefont {Jordan}}\ and\ \bibinfo {author} {\bibfnamefont {E.}~\bibnamefont {Wigner}},\ }\href {https://doi.org/10.1007/bf01331938} {\bibfield  {journal} {\bibinfo  {journal} {Zeitschrift für Physik}\ }\textbf {\bibinfo {volume} {47}},\ \bibinfo {pages} {631–651} (\bibinfo {year} {1928})}\BibitemShut {NoStop}%
\bibitem [{\citenamefont {Bravyi}\ and\ \citenamefont {Kitaev}(2002)}]{Bravyi2002}%
  \BibitemOpen
  \bibfield  {author} {\bibinfo {author} {\bibfnamefont {S.~B.}\ \bibnamefont {Bravyi}}\ and\ \bibinfo {author} {\bibfnamefont {A.~Y.}\ \bibnamefont {Kitaev}},\ }\href {https://doi.org/10.1006/aphy.2002.6254} {\bibfield  {journal} {\bibinfo  {journal} {Annals of Physics}\ }\textbf {\bibinfo {volume} {298}},\ \bibinfo {pages} {210–226} (\bibinfo {year} {2002})}\BibitemShut {NoStop}%
\bibitem [{\citenamefont {Feng}\ \emph {et~al.}(2017)\citenamefont {Feng}, \citenamefont {Zhang}, \citenamefont {Fan}, \citenamefont {Mei}, \citenamefont {Chen},\ and\ \citenamefont {Jia}}]{Feng2017FermiCavity}%
  \BibitemOpen
  \bibfield  {author} {\bibinfo {author} {\bibfnamefont {Y.}~\bibnamefont {Feng}}, \bibinfo {author} {\bibfnamefont {K.}~\bibnamefont {Zhang}}, \bibinfo {author} {\bibfnamefont {J.}~\bibnamefont {Fan}}, \bibinfo {author} {\bibfnamefont {F.}~\bibnamefont {Mei}}, \bibinfo {author} {\bibfnamefont {G.}~\bibnamefont {Chen}},\ and\ \bibinfo {author} {\bibfnamefont {S.}~\bibnamefont {Jia}},\ }\href {https://doi.org/10.1038/s41598-017-10686-3} {\bibfield  {journal} {\bibinfo  {journal} {Scientific Reports}\ }\textbf {\bibinfo {volume} {7}},\ \bibinfo {pages} {10568} (\bibinfo {year} {2017})}\BibitemShut {NoStop}%
\bibitem [{\citenamefont {Konishi}\ \emph {et~al.}(2021)\citenamefont {Konishi}, \citenamefont {Roux}, \citenamefont {Helson},\ and\ \citenamefont {Brantut}}]{Brantut2021PairPolaritons}%
  \BibitemOpen
  \bibfield  {author} {\bibinfo {author} {\bibfnamefont {H.}~\bibnamefont {Konishi}}, \bibinfo {author} {\bibfnamefont {K.}~\bibnamefont {Roux}}, \bibinfo {author} {\bibfnamefont {V.}~\bibnamefont {Helson}},\ and\ \bibinfo {author} {\bibfnamefont {J.-P.}\ \bibnamefont {Brantut}},\ }\href {https://doi.org/10.1038/s41586-021-03731-9} {\bibfield  {journal} {\bibinfo  {journal} {Nature}\ }\textbf {\bibinfo {volume} {596}},\ \bibinfo {pages} {509–513} (\bibinfo {year} {2021})}\BibitemShut {NoStop}%
\bibitem [{\citenamefont {Baumgartner}\ \emph {et~al.}(2025)\citenamefont {Baumgartner}, \citenamefont {Pelliconi}, \citenamefont {Bandyopadhyay}, \citenamefont {Orsi}, \citenamefont {Sauerwein}, \citenamefont {Hauke}, \citenamefont {Brantut},\ and\ \citenamefont {Sonner}}]{baumgartner2025quantumsimulationsachdevyekitaevmodel}%
  \BibitemOpen
  \bibfield  {author} {\bibinfo {author} {\bibfnamefont {R.}~\bibnamefont {Baumgartner}}, \bibinfo {author} {\bibfnamefont {P.}~\bibnamefont {Pelliconi}}, \bibinfo {author} {\bibfnamefont {S.}~\bibnamefont {Bandyopadhyay}}, \bibinfo {author} {\bibfnamefont {F.}~\bibnamefont {Orsi}}, \bibinfo {author} {\bibfnamefont {N.}~\bibnamefont {Sauerwein}}, \bibinfo {author} {\bibfnamefont {P.}~\bibnamefont {Hauke}}, \bibinfo {author} {\bibfnamefont {J.-P.}\ \bibnamefont {Brantut}},\ and\ \bibinfo {author} {\bibfnamefont {J.}~\bibnamefont {Sonner}},\ }\href {https://arxiv.org/abs/2411.17802} {\bibinfo {title} {Quantum simulation of the sachdev-ye-kitaev model using time-dependent disorder in optical cavities}} (\bibinfo {year} {2025}),\ \Eprint {https://arxiv.org/abs/2411.17802} {arXiv:2411.17802 [quant-ph]} \BibitemShut {NoStop}%
\bibitem [{\citenamefont {Wick}(1950)}]{Wick50}%
  \BibitemOpen
  \bibfield  {author} {\bibinfo {author} {\bibfnamefont {G.~C.}\ \bibnamefont {Wick}},\ }\href {https://doi.org/10.1103/PhysRev.80.268} {\bibfield  {journal} {\bibinfo  {journal} {Phys. Rev.}\ }\textbf {\bibinfo {volume} {80}},\ \bibinfo {pages} {268} (\bibinfo {year} {1950})}\BibitemShut {NoStop}%
\bibitem [{\citenamefont {Mazyavkina}\ \emph {et~al.}(2021)\citenamefont {Mazyavkina}, \citenamefont {Sviridov}, \citenamefont {Ivanov},\ and\ \citenamefont {Burnaev}}]{Mazyavkina2020}%
  \BibitemOpen
  \bibfield  {author} {\bibinfo {author} {\bibfnamefont {N.}~\bibnamefont {Mazyavkina}}, \bibinfo {author} {\bibfnamefont {S.}~\bibnamefont {Sviridov}}, \bibinfo {author} {\bibfnamefont {S.}~\bibnamefont {Ivanov}},\ and\ \bibinfo {author} {\bibfnamefont {E.}~\bibnamefont {Burnaev}},\ }\href {https://doi.org/10.1016/j.cor.2021.105400} {\bibfield  {journal} {\bibinfo  {journal} {Computers \& Operations Research}\ }\textbf {\bibinfo {volume} {134}},\ \bibinfo {pages} {105400} (\bibinfo {year} {2021})}\BibitemShut {NoStop}%
\bibitem [{\citenamefont {Shahriari}\ \emph {et~al.}(2016)\citenamefont {Shahriari}, \citenamefont {Swersky}, \citenamefont {Wang}, \citenamefont {Adams},\ and\ \citenamefont {de~Freitas}}]{Shahriari2016}%
  \BibitemOpen
  \bibfield  {author} {\bibinfo {author} {\bibfnamefont {B.}~\bibnamefont {Shahriari}}, \bibinfo {author} {\bibfnamefont {K.}~\bibnamefont {Swersky}}, \bibinfo {author} {\bibfnamefont {Z.}~\bibnamefont {Wang}}, \bibinfo {author} {\bibfnamefont {R.~P.}\ \bibnamefont {Adams}},\ and\ \bibinfo {author} {\bibfnamefont {N.}~\bibnamefont {de~Freitas}},\ }\href {https://doi.org/10.1109/JPROC.2015.2494218} {\bibfield  {journal} {\bibinfo  {journal} {Proceedings of the IEEE}\ }\textbf {\bibinfo {volume} {104}},\ \bibinfo {pages} {148} (\bibinfo {year} {2016})}\BibitemShut {NoStop}%
\bibitem [{\citenamefont {Kanatbekova}\ \emph {et~al.}(2025)\citenamefont {Kanatbekova}, \citenamefont {Maio},\ and\ \citenamefont {Brandic}}]{kanatbekova2025qubitefficientquboformulationconstrained}%
  \BibitemOpen
  \bibfield  {author} {\bibinfo {author} {\bibfnamefont {M.}~\bibnamefont {Kanatbekova}}, \bibinfo {author} {\bibfnamefont {V.~D.}\ \bibnamefont {Maio}},\ and\ \bibinfo {author} {\bibfnamefont {I.}~\bibnamefont {Brandic}},\ }\href {https://arxiv.org/abs/2509.08080} {\bibinfo {title} {Qubit-efficient qubo formulation for constrained optimization problems}} (\bibinfo {year} {2025}),\ \Eprint {https://arxiv.org/abs/2509.08080} {arXiv:2509.08080 [cs.ET]} \BibitemShut {NoStop}%
\bibitem [{\citenamefont {Montanez}(2024)}]{AlejandroMontanez2024}%
  \BibitemOpen
  \bibfield  {author} {\bibinfo {author} {\bibfnamefont {A.}~\bibnamefont {Montanez}},\ }\href@noop {} {\bibinfo {title} {Quadratic unconstrained binary optimization}},\ \bibinfo {howpublished} {\url{https://pennylane.ai/qml/demos/tutorial_QUBO}} (\bibinfo {year} {2024})\BibitemShut {NoStop}%
\bibitem [{\citenamefont {Shi}\ \emph {et~al.}(2018)\citenamefont {Shi}, \citenamefont {Demler},\ and\ \citenamefont {{Ignacio Cirac}}}]{SHI2018245}%
  \BibitemOpen
  \bibfield  {author} {\bibinfo {author} {\bibfnamefont {T.}~\bibnamefont {Shi}}, \bibinfo {author} {\bibfnamefont {E.}~\bibnamefont {Demler}},\ and\ \bibinfo {author} {\bibfnamefont {J.}~\bibnamefont {{Ignacio Cirac}}},\ }\href {https://doi.org/10.1016/j.aop.2017.11.014} {\bibfield  {journal} {\bibinfo  {journal} {Annals of Physics}\ }\textbf {\bibinfo {volume} {390}},\ \bibinfo {pages} {245} (\bibinfo {year} {2018})}\BibitemShut {NoStop}%
\end{thebibliography}
\end{document}